\documentclass[pdflatex,sn-mathphys-num]{sn-jnl}

\usepackage{graphicx}%
\usepackage{multirow}%
\usepackage{amsmath,amssymb,amsfonts}%
\usepackage{amsthm}%
\usepackage{mathrsfs}%
\usepackage[title]{appendix}%
\usepackage{xcolor}%
\usepackage{textcomp}%
\usepackage{manyfoot}%
\usepackage{booktabs}%
\usepackage{algorithm}%
\usepackage{algorithmicx}%
\usepackage{algpseudocode}%
\usepackage{listings}%
\usepackage{placeins}

\theoremstyle{thmstyleone}%
\newtheorem{thm}{Theorem}
\newtheorem{prop}[thm]{Proposition}%

\numberwithin{equation}{section}
\newtheorem{cor}[thm]{Corollary}

\newtheorem{rem}[thm]{Remark}
\newtheorem{lem}[thm]{Lemma}

\theoremstyle{thmstyletwo}%
\theoremstyle{thmstylethree}%

\newif\ifKWCShowRevisions
\ifdefined\KWCRevisionRed\KWCShowRevisionstrue\else\KWCShowRevisionsfalse\fi
\newcommand{\KWCRev}[1]{{\ifKWCShowRevisions\color{red}%
  \hypersetup{linkcolor=red,citecolor=red,urlcolor=red}\fi#1}}
\newcommand{\KWCLeftAffiliation}{\leftskip=12pt\relax
  \rightskip=12pt plus 1fil\relax\parfillskip=0pt\relax\parindent=0pt\relax}
\hypersetup{hypertexnames=false,linkcolor=black,citecolor=black,urlcolor=black}
\begin{document}

\title[From the KWC model to the Potts model]{From the Kobayashi--Warren--Carter model \\ to the Potts model in image analysis\vspace{0.7em}\\
\small{In the memory of Professor Robert V.~Kohn -- a great interdisciplinary mathematician}}


\author*[1]{\fnm{Yoshikazu} \sur{Giga}}\email{labgiga@ms.u-tokyo.ac.jp}

\author[2]{\fnm{Hirotoshi} \sur{Kuroda}}\email{
kuro@math.sci.hokudai.ac.jp}
\equalcont{These authors contributed equally to this work.}

\author[3]{\fnm{Jun} \sur{Okamoto}}\email{jun\_okamoto@meiji.ac.jp}
\equalcont{These authors contributed equally to this work.}

\author[4,5]{\fnm{Koya} \sur{Sakakibara}}\email{ksakaki@se.kanazawa-u.ac.jp}
\equalcont{These authors contributed equally to this work.}

\affil*[1]{\orgdiv{Graduate School of Mathematical Sciences}, \orgname{The University of Tokyo}, \orgaddress{\street{3-8-1 Komaba}, \city{Meguro-ku}, \postcode{153-8914}, \state{Tokyo}, \country{Japan}}}

\affil[2]{\orgdiv{Department of Mathematics, Faculty of Science}, \orgname{Hokkaido University}, \orgaddress{\street{Kita 10, Nishi 8, Kita-Ku}, \city{Sapporo}, \postcode{060-0810}, \state{Hokkaido}, \country{Japan}}}

\affil[3]{\KWCLeftAffiliation \orgdiv{Department of Mathematical and Statistical Sciences Based on Modeling and Analysis}, \orgname{Meiji University}, \orgaddress{\street{4-21-1 Nakano}, \city{Nakano-ku}, \postcode{164-8525}, \state{Tokyo}, \country{Japan}}}

\affil[4]{\KWCLeftAffiliation \orgdiv{Faculty of Mathematics and Physics, Institute of Science and Engineering}, \orgname{Kanazawa University}, \orgaddress{\street{Kakuma-machi}, \city{Kanazawa-shi}, \postcode{920-1192}, \state{Ishikawa}, \country{Japan}}}

\affil[5]{
\orgname{RIKEN iTHEMS}, \orgaddress{\street{2-1 Hirosawa}, \city{Wako-shi}, \postcode{351-0198}, \state{Saitama}, \country{Japan}}}

\abstract{In one space dimension, we prove that the Kobayashi--Warren--Carter (KWC) energy reduced over its order parameter approximates the Potts energy without fidelity. Computations with fidelity distinguish this static result from gradient-flow selection, which depends on relaxation, preparation and time stepping and can retain nonglobal states. For the sharp finite-parameter model we derive global two-step detection thresholds and contrast responses. Fixed-calibration comparisons with Potts, Rudin--Osher--Fatemi and discrete Mumford--Shah distinguish global reference solutions from finite-interface-width KWC stationary candidates.}

%


\maketitle
\section{Introduction} \label{SI} 

The Kobayashi--Warren--Carter (KWC) model is a typical model to track evolution of structures  in a multi-grain problem of materials science.
 The Potts model is nowadays a typical model for segmentation in image analysis.
 The purpose of this paper is to clarify relation of these two models, which are apparently very different.
 It turns out that the KWC model gives a good approximation of the Potts model.
 At finite parameters its jump cost depends on contrast, in contrast to the fixed cost of a Potts interface. We examine how this structural difference affects segmentation and how the coupled KWC gradient flow selects stationary states. The energy approximation does not by itself guarantee that a dissipative trajectory reaches a global Potts minimizer. Our computations separate static energy comparisons, state selection under relative relaxation and initial preparation, and sensitivity to temporal resolution.

The KWC model is introduced in \cite{KWC1}, \cite{KWC2}, \cite{WKC}.
 It is a kind of phase-field system in a bounded domain $\Omega$ in $\mathbb{R}^n$.
 It is formally a gradient flow of the energy
\begin{align}
&E_{\mathrm{KWC}}^{\varepsilon,s}(u,v)
:=\int_\Omega sv^2\,d|Du|
+E_{\mathrm{sMM}}^\varepsilon(v) \label{EIKWC} \\
&E_{\mathrm{sMM}}^\varepsilon(v)
:=\int_\Omega \left\{\frac{\varepsilon}{2}|\nabla v|^2
+\frac{1}{2\varepsilon}F(v)\right\}\,dx. \label{EIMM}
\end{align}
Here $\varepsilon$ and $s$ are positive parameters and $F(v)$ is a single-well potential which takes its minimum value zero only at $v=1$, typically $F(v)=a^2(v-1)^2$ with a constant $a>0$.
 The functional $E_{\mathrm{sMM}}^\varepsilon$ is often called a single-well Modica--Mortola functional.
 The variable $v$ is often called an order parameter to describe whether
 the material is amorphous or crystal state.
 The variable $u$ denotes the structure of materials such as an average angle of directions of a crystal.
 For small $\varepsilon>0$, to make the energy $E_{\mathrm{KWC}}^{\varepsilon,s}$ small the order parameter $v$ should be close to one where $u$ is close to a constant while $u$ can jump depending on how $v$ is away from one.
 This second observation came from the term $\int v^2\,d|Du|$ which is the weighted total variation of $u$ with weight $v^2$; it is often written as $\int v^2|Du|$.
 The place where $v$ is close to one is the place where the material is ordered such as a crystal.
 The place where $v$ is not close to one is amorphous and it is a grain boundary.
 Its thickness is order $\varepsilon$.
 This naive observation is justified as the Gamma convergence of energies \cite{GOU}, \cite{GOSU} for fixed $s$.
 There are various extensions of KWC model to study real problems in materials sciences; see e.g.\ \cite{KJOA}, \cite{MSW}.

The Potts model is introduced by \cite{Pot} in a discrete setting.
 It is considered as an extension of Ising models in statistical physics.
 For continuous setting, it was first proposed by \cite{MS} to compare with what is called Mumford--Shah energy.
 Its explicit form for a piecewise function $u$ is
\begin{equation} \label{EIP}
    E_g(u)=c_P\mathcal{H}^{n-1}(J_u)+\mathcal{F}(u), \quad
    \mathcal{F}(u)=\frac\lambda2\int_\Omega|u-g|^2\,dx
\end{equation}
with a positive constant $c_P$, where $\mathcal{F}$ is a fidelity term with the fidelity constant $\lambda>0$ and $g$ is a given function (original image).
 Here $J_u$ denotes
 the set of jump discontinuities of $u$ and $\mathcal{H}^{n-1}$ denotes the $n-1$ dimensional Hausdorff measure.
 The Mumford--Shah energy is of the form
\begin{equation} \label{EIMS}
    E_{\mathrm{MS}g}^s(u)
    =E_{\mathrm{MS}}^s(u)+\mathcal{F}(u), \quad
    E_{\mathrm{MS}}^s(u)
    =\frac{s}{2}\int_{\Omega\setminus J_u}|\nabla u|^2\,dx+\alpha\mathcal{H}^{n-1}(J_u)
\end{equation}
with some $\alpha>0$.
 Here $u$ may not be piecewise constant.
 Both $E_g$ and $E_{\mathrm{MS}g}^s$ are useful in segmentation of images.

We would like to see that KWC model with fidelity ``approximates" $E_g$ as $\varepsilon\downarrow0$, $s\to\infty$.
 The limit $\varepsilon\downarrow0$ is often called a sharp interface limit.
 To state such a statement we introduce
\[
    \mathcal{E}_s^\varepsilon(u)
    :=\inf_{v\in H^1(\Omega)}E_{\mathrm{KWC}}^{\varepsilon,s}(u,v).
\]
For technical reasons, we restrict ourselves just in one-dimensional setting, i.e., $n=1$ so that $\Omega$ is a bounded open interval $I$.
 We take $F(v)=a^2(v-1)^2$ but it can be generalized as stated in Theorem~\ref{TMG2}.
 For a function of bounded variation $u$ in $I$, i.e., $u\in BV(I)$ we set
\[
\mathcal{E}_\infty(u)=
      \left\{ 
  \begin{alignedat}{2}   
    &c_P\# J_u, &&\quad u\ \text{is piecewise constant,} \\   
    &\infty, &&\quad\text{otherwise,} 
  \end{alignedat} 
  \right.
\]
where $\#A=\mathcal{H}^0(A)$ is the number of a set $A$.
\begin{thm} \label{TIM1}
Let us consider $\mathcal{E}_s^\varepsilon$ on $BV(I)$.
 Then $\mathcal{E}_s^\varepsilon$ converges to $\mathcal{E}_\infty$ as $(\varepsilon,1/s)\to(0,0)$ in the sence of Gamma convergence in $L^1(I)$ with $c_P=2\int_0^1\sqrt{F(\sigma)}\,d\sigma$.
 In other words,
\begin{enumerate}
    \item[(i)] (lower semicontinuity) 
    $\mathcal{E}_\infty(u)\le\varliminf_{m\to\infty}\mathcal{E}_{s_m}^{\varepsilon_m}(u_m)$ provided that $u_m\to u$ in $L^1(I)$ and $(\varepsilon_m,1/s_m)\to(0,0)$ as $m\to\infty$.
    \item[(i\hspace{-0.1em}i)] (recovery sequence) 
    For $u\in BV(I)$, there is a sequence $u^{\varepsilon,s}\to u$ in $L^1(I)$ as $(\varepsilon,1/s)\to(0,0)$ such that
    \begin{equation} \label{EIRe}
    \mathcal{E}_\infty(u)=\lim_{\substack{\varepsilon\downarrow0\\s\to\infty}}\mathcal{E}_s^\varepsilon(u^{\varepsilon,s}).
    \end{equation}
    (In fact, we are able to take $u^{\varepsilon,s}=u$.)
\end{enumerate}
\end{thm}
\begin{cor} \label{CIM1}
For $g\in L^2(I)$, $\mathcal{E}_s^\varepsilon+\mathcal{F}$ converges to $E_g$ as $(\varepsilon,1/s)\to(0,0)$ in the sense of Gamma convergence on $BV(I)$ endowed with the $L^2(I)$ topology.
\end{cor}

\begin{proof}[Proof of Corollary~\ref{CIM1}]
Every $BV$ function on the bounded interval $I$ belongs to $L^2(I)$.
Let $u_m,u\in BV(I)$ with $u_m\to u$ in $L^2(I)$, and let
$\varepsilon_m>0$, $s_m>0$ satisfy $\varepsilon_m\to0$, $s_m\to\infty$.
Since
\[
 \|u_m-u\|_{L^1(I)}\le |I|^{1/2}\|u_m-u\|_{L^2(I)},
\]
Theorem~\ref{TIM1} applies to the liminf. Moreover,
$\mathcal F(u)=\frac\lambda2\|u-g\|_{L^2(I)}^2$ is continuous in $L^2(I)$, so
\[
 \varliminf_{m\to\infty}
 \{\mathcal E_{s_m}^{\varepsilon_m}(u_m)+\mathcal F(u_m)\}
 \ge \mathcal E_\infty(u)+\mathcal F(u).
\]
For recovery, the constant sequence $u_m=u$ supplied by
Theorem~\ref{TIM1} also converges in $L^2(I)$ and leaves the fidelity
unchanged. This proves the assertion.
\end{proof}
 Let us briefly explain the idea of the proof of Theorem~\ref{TIM1}.
 The proof of \eqref{EIRe} with $u^{\varepsilon,s}=u$ is not difficult by choosing $v^\varepsilon$ of $E_{\mathrm{KWC}}^{\varepsilon,s}(u,v)$ with given $u$ in a suitable way.
 See Section~\ref{SSK} for the detail.
 The lower semicontinuity (i) is more difficult to prove.
 The key step is the lower continuous part of the Gamma convergence of $E_{\mathrm{KWC}}^{\varepsilon,s}$ as $\varepsilon\downarrow0$ for fixed $s$.
 In \cite{GOU} it is shown that
\begin{equation} \label{EILC}
    E_{\mathrm{KWC}}^{0,s}(u,\Xi)
    \le\varliminf_{\varepsilon\downarrow0} E_{\mathrm{KWC}}^{\varepsilon,s}(u_\varepsilon,v_\varepsilon)
\end{equation}
as $u_\varepsilon\to u$ in $L^1(\Omega)$ and \KWCRev{$v_\varepsilon\xrightarrow{g}\bar\Xi$ in the graph topology on $\bar I$, where $\Xi=\bar\Xi|_I$ is the interior restriction, a} \KWCRev{set-valued} function of the form
\begin{equation} \label{EIXi}
    \Xi(x)=
  \begin{cases}   
    [\xi_i^-,\xi_i^+], \quad x=x_i\in\Sigma, \\
    \{1\}, \quad x\in I\setminus\Sigma,
  \end{cases}
\end{equation}
\KWCRev{Here $\bar\Sigma=\{x\in\bar I:\bar\Xi(x)\ne\{1\}\}$ is the at most countable set of defects of the full graph in \cite{GOU}. Its interior defects form $\Sigma=\bar\Sigma\cap I$, and its boundary defects form $\bar\Sigma\cap\partial I$. For $x_i\in\Sigma$, the endpoints satisfy $\xi_i^-\le1\le\xi_i^+$ and $\xi_i^-<\xi_i^+$.} We retain only its interior energy below; discarding the nonnegative boundary contributions preserves the lower bound \eqref{EILC}. For recovery we will choose graphs without boundary defects, without imposing a new boundary condition on the original problem.
 We set
\[
    \xi^-(x)=\min\Xi(x), \quad
    \xi^+(x)=\max\Xi(x).
\]
We notice that the set $J_u$ is at most countable.
 The limit 
 energy $E_{\mathrm{KWC}}^{0,s}$ is of the form
\begin{equation}\label{EIGL}
\begin{aligned}
 E_{\mathrm{KWC}}^{0,s}(u,\Xi)
 ={}&s\int_{I\setminus J_u}d|Du|
   +s\sum_{x\in J_u}\bigl((\xi^-(x))_+\bigr)^2|[u](x)|\\
 &+2\sum_{x\in\Sigma}
       \bigl\{G(\xi^-(x))+G(\xi^+(x))\bigr\},
\end{aligned}
\end{equation}
\[
 G(\xi)=\left|\int_1^\xi\sqrt{F(\sigma)}\,d\sigma\right|.
\]
Here $[u](x)=u(x+0)-u(x-0)$, $(b)_+=\max\{b,0\}$, and
$\xi^-(x)=\xi^+(x)=1$ outside $\Sigma$.
The superscript $+$ in $\xi^+$ denotes the upper endpoint of $\Xi$, not
the positive-part operation. \KWCRev{The positive-part operation $(\cdot)_+$ in \eqref{EIGL} was omitted in \cite{GOU} and corrected in \cite[Remark~4(iii)]{GOSU}.} \KWCRev{See} also that paper for the multi-dimensional version.
\KWCRev{The full graph convergence $v_\varepsilon\xrightarrow{g}\bar\Xi$ is understood as in \cite{GOU}.}
For fixed $u$, defects outside $J_u$ can be removed and each remaining
interval can be reduced to $[\eta,1]$, $0\le\eta\le1$, without increasing
the energy; the reduction is detailed in Section~\ref{SSK}.
 We next observe that
\[
    \inf_\Xi E_{\mathrm{KWC}}^{0,s}(u,\Xi)=sTV_{K_s}(u)
\]
with
\begin{equation} \label{EIKD}
    K_s(\rho)=\inf_{\xi\ge0}\left(\xi^2\rho+2G(\xi)/s\right)
    \quad\text{for}\quad \rho\ge0,
\end{equation}
where
\begin{equation} \label{EIKWCTV}
    TV_{K_s}(u)=\int_{I\setminus J_u}d|Du|
    +\sum_{x_j\in J_u}K_s\left(\left|u(x_j+0)-u(x_j-0)\right|\right);
\end{equation}
see Section~\ref{SSK}.
 In the case $F(v)=a^2(v-1)^2$, an elementary observation shows that $K_s(\rho)=\frac{\rho}{1+\rho s/a}$.
 This type of $TV_{K_s}$ is sometimes called the total variation energy of Kobayashi--Warren--Carter type.
It is easy to see that
\[
    sK_s(\rho)\uparrow c_P=2G(0)\qquad(\rho>0)
\]
as $s\uparrow\infty$.
 (In our example $c_P=a$.)
 From \eqref{EILC}, we conclude that
\[
    \mathcal{E}_\infty(u)
    =\lim_{s\to\infty}sTV_{K_s}(u)
    \le\varliminf_{\substack{\varepsilon\downarrow0\\s\to\infty}}E_{\mathrm{KWC}}^{\varepsilon,s}(u^{\varepsilon,s},v^{\varepsilon,s})
\]
we take a minimizer $v_\varepsilon$ of $E_{\mathrm{KWC}}^{\varepsilon,s}(u^{\varepsilon,s},\cdot)$ and use compactness \cite{GOU} of $\{v_\varepsilon\}$ to conclude that right-hand side agrees with $\varliminf\mathcal{E}_s^\varepsilon(u^{\varepsilon,s})$.
 This is a rough idea of the proof.
 We note that the graph compactness in \cite{GOU} is crucial for our argument and this is why it is not clear whether or not a multi-dimensional version of Theorem~\ref{TIM1} is still valid although it is likely.

We note that a similar argument shows the Gamma convergence of $\mathcal{E}_s^\varepsilon$ to $\mathcal{E}_s$ as $\varepsilon\downarrow0$.
 For $sTV_{K_s}$ we are able to prove convergence to $\mathcal{E}_\infty$ as $s\uparrow\infty$ for more general choice of $K$.
 We shall discuss these properties in Section~\ref{SST}.

Let us consider a minimizing problem of $\mathcal{E}_s^\varepsilon+\mathcal{F}$ other than the Potts energy $E_g=\mathcal{E}_\infty+\mathcal{F}$.
 This energy seems to be also useful in image segmentation problem.
 We consider an $L^2$-gradient flow of $E_{\mathrm{KWC}}^{\varepsilon,s}+\mathcal{F}$ with $F(v)=a^2(v-1)^2$.
 The system is
\begin{equation}
\begin{gathered} \label{EIEK}
    \tau_{\varepsilon,s}v_t=\varepsilon\Delta v-\frac{a^2(v-1)}{\varepsilon}-2sv|Du|, \\
    \tau_0 u_t=s\operatorname{div}\left(v^2\frac{\nabla u}{|\nabla u|}\right)-\lambda(u-g),
\end{gathered}    
\end{equation}
where $\tau_{\varepsilon,s}$ and $\tau_0$ are positive constants.
 If $\varepsilon$ is small, then the place when $v\neq1$ becomes very thin and we are able to track evolution of $v$ at that place.
 For this problem, the scaling of time $t$ is important.
 It turns out that if we take
\[
    \tau_{\varepsilon,s}=\tau_1/\varepsilon, \quad
    \tau_1>0\ \text{(constant),}
\]
then we are able to characterize the evolution of $v$ where $v\neq1$ by using a fractional time gradient flow of $E_{\mathrm{KWC}}^{0,s}$ for a fixed $s$ when $\lambda=0$; see \cite{GKKOSU}.
 This scale describes a nontrivial interfacial relaxation regime under the assumptions of the cited result. With fidelity and finite parameters, the relative coefficients also influence which stationary state is reached. Neither long-time energy decrease nor increasing $s$ guarantees global minimization.

\KWCRev{Section~\ref{SCE} establishes joint Gamma convergence of the phase-reduced KWC energies to the Potts energy as $\varepsilon\downarrow0$ and $s\to\infty$. Theorem~\ref{TIM1} uses the $L^1(I)$ topology, while Corollary~\ref{CIM1} includes fidelity on $BV(I)$ endowed with the $L^2(I)$ topology. Consequently, any sequence of global minimizers of the reduced energies with fidelity that converges in this topology has a global minimizer of $E_g$ as its limit. Compactness to obtain such a subsequence must be established separately, for example through equicoercivity; Gamma convergence alone does not supply it. Under its potential assumptions and a bounded single-well energy, \cite[Theorem~2.2]{GOU} gives one-dimensional graph compactness of the phase variable. No corresponding higher-dimensional sliced-graph compactness theorem is established in \cite{GOSU}. This phase-variable result alone does not establish $L^2(I)$-equicoercivity of the present reduced energies with fidelity in the joint limit. These static results neither imply convergence of the coupled KWC gradient flows nor guarantee global minimality of their finite-parameter long-time states.}

\KWCRev{Section~\ref{SR} examines numerical state selection at finite parameters by varying phase initialization (uniform at one or equilibrated for the chosen initial image profile), relative relaxation (changing $\tau_{\varepsilon,s}$ in \eqref{EIEK} with $\tau_0=1$), continuation (increasing $s$ and using the preceding endpoint of both variables as new initial data), and temporal resolution (changing or refining the numerical time step). The relaxation coefficient is distinct from the time step. Section~\ref{SR} defines the discrete variables and updates. These choices can change the selected numerical stationary candidate.} \KWCRev{Explicit competitors have lower values of the same finite-parameter KWC energy than some selected stationary states, so those states are not global minimizers.} \KWCRev{These competitors use the same spatial discretization. Coarse dissipative steps can select different endpoints from refined steps, even when the coarse endpoint has lower energy; dissipation alone therefore supplies no global certificate. Section~\ref{SCO} separates these selection effects from exact variational results: for sharp finite-$s$ two-step data, Proposition~\ref{prop:two-step} gives the global detection threshold, coexistence at a discontinuous threshold and positive-contrast shrinkage. At fixed calibration, a signal with slopes and a jump then compares finite-$\varepsilon$ KWC stationary candidates with global solutions of the specified discrete Potts and Mumford--Shah problems and the convex ROF minimizer. These shape comparisons do not rank models by raw values of their different energies.}
\par\noindent\textbf{A brief overview of related works.}
 The KWC model introduced by \cite{KWC1} is actually a gradient flow of $E_{\mathrm{KWC}}^{\varepsilon,s}(u,v)$.
 They even consider a weighted $L^2$-gradient flow.
 In our wording, we consider \eqref{EIEK} with $\lambda=0$ and $\tau_0$ replaced by $\alpha(v)$, a non-negative function of $v$.
 Its explicit form for $s=1$ is
\begin{align*}
    \tau_{\varepsilon,1}v_t&=\varepsilon\Delta v+\frac{a^2(1-v)}{\varepsilon}-2v|Du| \\
    \alpha(v)u_t&=\operatorname{div}\left(v^2\frac{\nabla u}{|\nabla u|}\right)
\end{align*}
We take $s=\varepsilon$, $\nu=\varepsilon^2$, $\tau^1=\tau_{\varepsilon,1}\varepsilon$, $a=1$, $\alpha(v)=\tau^0v^2/\varepsilon$ and obtain an original form of KWC gradient flow equation
\begin{align}
    \tau^1v_t&=\nu\Delta v+1-v-2sv|Du| \label{EIEK1}\\
    \tau^0v^2u_t&=s\operatorname{div}\left(v^2\frac{\nabla u}{|\nabla u|}\right), \label{EIEK2}
\end{align}
where $\tau^1$ and $\tau^0$ are positive parameters.

We note that unique solvability of the initial value problem for \eqref{EIEK1}, \eqref{EIEK2} is a still open problem even in one-dimensional setting.
 There are several reasons.
 The \eqref{EIEK2} has a strong singularity at $\nabla u=0$.
 Moreover, coefficients of $u_t$ and $\nabla u/|\nabla u|$ vanishes where $v=0$.
 To avoid this difficulty, a modified equation like
\begin{equation} \label{EIEK3}
    \tau^0(v^2+\delta)u_t
    =s\operatorname{div}\left((v^2+\delta')\frac{\nabla u}{|\nabla u|}
      +\mu\nabla u\right)
\end{equation}
is often considered instead of \eqref{EIEK2} with $\delta>0$, $\delta'\ge0$ and $\mu\ge0$ satisfying $\delta'+\mu>0$.
With this convention the linear diffusion coefficient is $s\mu$;
the diffusion parameter in \cite{IKY08} corresponds to $\nu=s\mu$.
 The global-in-time existence of a solution to \eqref{EIEK1} and \eqref{EIEK3}
 with its large time behavior is established under several homogeneous boundary conditions by a group led by N.~Kenmochi and K.~Shirakawa (\cite{IKY08}, \cite{IKY09}, \cite{IKY12}, \cite{KY10}, \cite{MS14}, \cite{MSW17}, \cite{SW14}, \cite{SWY}, \cite{WS}).
 These studies include the case when $\tau^0(v^2+\delta)u_t$ is replaced by $\tau^0u_t$.
 In \cite{IKY09} and \cite{WS} the case $\delta=0$ is included.
 Unfortunately, the uniqueness of their solution is only known in one-dimensional setting under the relaxation parameter $\mu>0$ \cite[Theorem~2.2]{IKY08}.
 Although this result is extended to the case when $u$ is \KWCRev{$SO(3)$-valued} \cite{MSW}, the uniqueness result is still restricted in one-dimensional setting even under the assumption $\mu>0$.
 For more reference related to solvability see \cite{GKKOSU}.

We next mention a singular limit of $E_{\mathrm{KWC}}^{\varepsilon,s}+\mathcal{F}$ to $E_{\mathrm{KWC}}^{0,s}+\mathcal{F}$ as $\varepsilon\downarrow0$.
 This topic is well studied in \cite{GOU} for one-dimensional setting and in \cite{GOSU} for multi-dimensional setting.
 As noticed in these papers, this singular limit is closely related to the singular limit of the Ambrosio--Tortorelli energy
\[
    E_{\mathrm{AT}g}^{\varepsilon,s}(u,v)=\frac{s}{2}\int_\Omega v^2|\nabla u|^2\, dx
    +E_{\mathrm{sMM}}^\varepsilon(v)+\mathcal{F}(u)
\]
to the Mumford--Shah energy $E_{\mathrm{MS}g}^s$ defined by \eqref{EIMS} with some $\alpha$; see \cite{AT90}, \cite{AT92}, \cite{FL17}.
 Our total variation type energy plus fidelity $\mathcal{E}_s+\mathcal{F}$ measures jumps not only by its size but also by its ``strength."
 Note that we need to discuss $E_{\mathrm{MS}}^s+\mathcal{F}$ not in usual $BV(\Omega)$ space but the space $SBV(\Omega)$ of special $BV$ functions, which have no Cantor part for $|Du|$ since minimizer in $BV(\Omega)$ is often achieved at a function what we do not want to find.
 See a book \cite{AFP} for details.

We next review the total variation energy of KWC energy defined by \eqref{EIKWCTV} with \eqref{EIKD}.
 The density function of jumps is determined as a kind of concave dual from $G$.
 According to \cite[Section~5]{GKKOS}, this $K=K_s$ is a concave, strictly monotone, bounded function with $K_s(\rho)/\rho\to1$ for $\rho\downarrow0$. \KWCRev{This is condition (K3), stated in Section~\ref{SST}.}
 Moreover, it has the property
\begin{enumerate}
\item[(K2)] For any $M>0$, there exists a positive constant $C_M$ such that
\[
    K(\rho_1)+K(\rho_2)
    \ge K(\rho_1+\rho_2)+C_M\rho_1 \rho_2
\]
for any $\rho_1,\rho_2\ge0$ with $\rho_1+\rho_2\le M$.
\end{enumerate}
This condition is certainly stronger than the subadditivity.
\begin{enumerate}
\item[(K2w)] $K(\rho_1)+K(\rho_2)\ge K(\rho_1+\rho_2)$ for any $\rho_1,\rho_2\ge0$
\end{enumerate}
since $K(\rho)=\rho$ satisfies (K2w) but does not satisfy (K2).
 This strong subadditivity (K2) gives a completely different property of $TV_K+\mathcal{F}$ as proved in \cite{GKKOS} and \cite{GKKS}.
 For $K(\rho)=\rho$, $TV_K+\mathcal{F}$ is nothing but the Rudin--Osher--Fatemi energy \cite{ROF}.
 In this case, for a minimizer $u$, its jump set $J_u$ is contained in $J_g$, where $g\in BV(\Omega)$ is the original image, i.e., the function appeared in $\mathcal{F}$; see e.g.\ \cite{CL}.
 There are many researches for regularity problem of the original $TV_K+\mathcal{F}$ with $K(\rho)=\rho$.
 Since a brief history is given in \cite{GKKOS}, we do not repeat it here.
 \KWCRev{Under (K1)--(K3), \cite[Theorem~1.1]{GKKOS} shows in one dimension that every global minimizer of $TV_K+\mathcal F$ is piecewise constant for $g\in C(\bar I)$; the finite number $m$ of jumps has an explicit bound depending on $|I|\lambda$ and $M=\max g-\min g$. For general $g\in L^\infty(I)$, including bounded piecewise-continuous data, \cite[Corollary~1.5]{GKKS} guarantees the existence of at least one piecewise-constant global minimizer with finitely many jumps. We expect that every global minimizer is piecewise constant for arbitrary $g\in L^\infty(I)$. This stronger assertion is not established here.}
 If $g$ is monotone, we have a stronger estimate
\[
    m\le3\lceil|I|\lambda/(2C_M)\rceil-2
\]
as shown in \cite{GKKS}, where $\lceil r\rceil$ denotes the ceiling function, i.e., $\lceil r\rceil=r$ if $r$ is an integer and $\lceil	r\rceil=[r]+1$ if $r$ is not an integer where $[r]$ denotes the largest integer less than $r$.
 For the Potts energy $\mathcal{E}_\infty+\mathcal{F}=E_g$,
piecewise constancy is already part of the finite-energy domain.
Its jump cost $K(0)=0$, $K(\rho)=c_P$ for $\rho>0$ does not satisfy (K3).
For $g\in C(\bar I)$, the applicable jump-count estimate is provided by
\cite[Theorem~1.4 and Corollary~1.3]{GKKOS}: Theorem~1.4 extends these
conclusions to piecewise constant minimizers under (K3w) in place of (K3).
\KWCRev{Here (K3w) means that, for every $M>0$, there exists $c_M>0$ such that $K(\rho)>c_M\rho$ for $0<\rho\le M$. The Potts jump cost satisfies this condition, for example with $c_M=c_P/(2M)$. The cited result assumes piecewise constancy; it does not infer it for all $BV$ minimizers under (K3w).}
 Note that $m+1$ is the number of segments.

\KWCRev{Nonuniqueness of global minimizers of the sharp KWC-type energy is already known for the linear datum $g(x)=x$ and $K(r)=r/(1+r)$: \cite[Corollary~1.7]{GKKS} gives a fidelity parameter for which a one-jump and a two-jump global minimizer coexist. This variational nonuniqueness differs from the selection of finite-$\varepsilon$ stationary candidates by the coupled evolution in Section~\ref{SR}.}
 For each fixed positive penalty $\gamma$, the discrete Potts functional
$\gamma\#J(u)+\sum_i|u_i-g_i|^2$ has a unique minimizer for Lebesgue
almost every data vector $g$ \cite[Theorem~2.3.1]{Kem}.
The exceptional null set $N_\gamma$ lies in the data space and may depend
on $\gamma$. For uniform cell length $h$, our normalization corresponds
to $\gamma=2a/(\lambda h)$. \KWCRev{The almost-everywhere statement concerns the data vector $g$ for each fixed $\gamma$; it does not guarantee uniqueness for an arbitrarily prescribed $g$, or imply almost-everywhere uniqueness in $\gamma$ for that fixed $g$.}
 In \cite{GKKS}, we study the dynamics numerically when the uniqueness of a minimizer fails.

The numerical study in \cite{GKKS} also treats nonuniqueness, oscillatory signals, denoising and comparisons with other energies. Here we focus on the connection to the Potts limit, the distinction between stationary-state selection and global minimization, and the combination of finite-$s$ global contrast response with an explicit calibration control. The examples are not intended to establish a generally superior segmentation model.

This paper is organized as follows.
 In Section~\ref{SCE}, we prove the Gamma convergence of $\mathcal{E}_s^\varepsilon\to\mathcal{E}_s$, $\mathcal{E}_s^\varepsilon\to\mathcal{E}_\infty$ as well as $sTV_{K_s}\to\mathcal{E}_\infty$.
 In Section~\ref{SR}, we study gradient-flow computations, their stationary-state selection and temporal verification, and a fixed-candidate static comparison.
 In Section~\ref{SCO}, we derive the global two-step response of the sharp-interface model and compare it with Potts and ROF, followed by a discrete mixed-signal comparison including Mumford--Shah.

\section{Convergence of energies} \label{SCE} 

In this section, we recall basic properties of energies obtained from the Kobayashi--Warren--Carter energy.
 We then give several convergence results.

\subsection{Total variation type energies} \label{SST} 

We recall total variation type energies discussed in \cite{GKKOS} and \cite{GKKS}.
 Let $K$ be a function measuring the strength of jumps of a function.
 We assume that $K$ fulfills the following properties.
\begin{enumerate}
    \item[(K1)] $K:[0,\infty)\to[0,\infty)$ is lower-semicontinuous, non-decreasing with $K(0)=0$.
    \item[(K2w)] $K$ is subadditive, i.e., $K(\rho_1+\rho_2)\le K(\rho_1)+K(\rho_2)$ for any $\rho_1,\rho_2\ge0$.
    \item[(K3)] $\lim_{\rho\downarrow0}K(\rho)/\rho=1$.
\end{enumerate}

We use a standard notation in \cite{AFP}.
 Let $\Omega$ be a domain in $\mathbb{R}^n$ and $u$ be a real-valued locally integrable function.
 The total variation of $u$ in $\Omega$ is defined as
\[
    TV(u)=\sup\left\{ \int_\Omega -u\operatorname{div}\varphi\, dx \biggm|
    \varphi\in C_c^\infty(\Omega,\mathbb{R}^n),\ 
    \left|\varphi(x)\right|\le1\ \text{in}\ \Omega\right\},
\]
where $C_c^\infty(\Omega,\mathbb{R}^n)$ denotes the space of all $\mathbb{R}^n$-valued smooth functions with compact support in $\Omega$.
 An integrable function, i.e., $u\in L^1(\Omega)$, is called a function of bounded variation if $TV(u)<\infty$.
 We denote
\[
    BV(\Omega)=\left\{u\in L^1(\Omega) \bigm|
    TV(u)<\infty\right\}
\]
which is called the space of functions of bounded variation.
 By Riesz's representation, $TV(u)<\infty$ if and only if the distributional derivative $Du$ of $u$ is finite Radon measure in $\Omega$ and its total variation in $\Omega$ equals $TV(u)$, i.e.,
\[
    |Du|(\Omega)=\int_\Omega d|Du|=TV(u).
\]

For $u\in BV(\Omega)$, $TV(u)$ has the following well-known representation; see e.g.\ \cite[Section~3.9]{AFP}.
\[
    TV(u)=\int_{\Omega\setminus J_u} d|Du|
    +\int_{J_u}|u^+-u^-|\,d\mathcal{H}^{n-1},
\]
where $J_u$ denotes the set of all jump points and $u^\pm$ is the trace of $u$ on $J_u$ from both sides.
 We measure the strength of jump $|u^+-u^-|$ by $K\left(|u^+-u^-|\right)$ and define
\[
    TV_K(u):=\int_{\Omega\setminus J_u} d|Du|
    +\int_{J_u}K\left(|u^+-u^-|\right)d\mathcal{H}^{n-1}.
\]
If $K(\rho)=\rho$, then $TV_K(u)=TV(u)$.
 If we consider one-dimensional case, i.e., $\Omega$ is an interval and $u$ is a piecewise constant function with finitely many jumps $z_1,z_2,\ldots,z_\ell$ then
\[
    TV_K(u)=\sum_{j=1}^\ell
    K\left(\left|u(z_j+0)-u(z_j-0)\right|\right)
\]
where $u(x\pm0)=\lim_{\delta\downarrow0}u(x\pm\delta)$.

We next recall a result of lower semicontinuity \cite[Proposition~2.4]{GKKOS}, which is a special version of \cite[Theorem~5.4]{AFP}.
\begin{prop} \label{PLS}
Assume that (K1), (K2w) and (K3).
 Then $TV_K$ is sequentially weakly$^*$ lower semiconinuous in $BV(\Omega)$, i.e., if $u_m\to u$ in $L^1(\Omega)$ and $Du_m\to Du$ weak$^*$ in the space of bounded measure, then
\[
    TV_K(u)\le\varliminf_{m\to\infty}TV_K(u_m).
\]
\end{prop}

We also need compactness \cite[Proposition~2.3]{GKKOS}.
\begin{prop} \label{PCom}
Assume that (K1) and (K3) are fulfilled.
 Assume that $\Omega$ is a bounded domain with Lipschitz boundary in $\mathbb{R}^n$.
 Let $\{u_m\}_{m=1}^\infty$ be a sequence in $BV(\Omega)$ such that
\[
    \sup_{m\ge1}TV_K(u_m)<\infty
    \quad\text{and}\quad
    \sup_{m\ge1}\|u_m\|_\infty<\infty,
\]
where $\|\cdot\|$ denotes the $L^\infty$-norm.
 Then, there is a subsequence $\{u_{m'}\}$ and $u\in BV(\Omega)$ such that $u_{m'}\to u$ weakly$^*$ in $BV(\Omega)$.
\end{prop}

This follows from a standard compactness result in $BV$ (\cite[Theorem~3.23]{AFP}) by (K1) and (K3).
 We next consider a family of $\{K_s\}_{s>0}$ where each $K_s$ satisfies (K1), (K2w) and (K3).
 We assume
\begin{enumerate}
    \item[(KM)] $sK_s\uparrow C_P$ as $s\to\infty$ for some positive constant $C_P$, i.e., $s_1K_{s_1}\le s_2K_{s_2}$ in $(0,\infty)$ for $s_1\le s_2$ and $\lim_{s\to\infty}sK_s=C_P$.
\end{enumerate}
If $K$ satisfies (K1), this condition (KM) requires that each $K_s$ is bounded on $[0,\infty)$.

We set for $u\in BV(\Omega)$,
\begin{align*}
&\mathcal{E}_s(u):=sTV_{K_s}(u), \\
&\mathcal{E}_\infty(u):=
      \left\{ 
  \begin{alignedat}{2}   
    &C_P\mathcal{H}^{n-1}(J_u) &&\quad\text{if}\quad |Du|\lfloor(\Omega\setminus J_u)=0, \\   
    &\infty &&\quad\text{if}\quad |Du|\lfloor(\Omega\setminus J_u)\neq0, 
  \end{alignedat} 
  \right.
\end{align*}
where $\mu\lfloor A$ is
a measure associated with $\mu$ defined by
\[
    (\mu\lfloor A)(W)=\mu(A\cap W), \quad
    W\subset\Omega.
\]

We would like to prove that $\mathcal{E}_s$ converges to $\mathcal{E}_\infty$ as $s\to\infty$ in the sense of Gamma convergence.
\begin{thm} \label{TMC1}
Assume (K1), (K2w), (K3) and (KM), and let $\Omega$ be a bounded
Lipschitz domain in $\mathbb R^n$. Let $s_m\to\infty$.
\begin{enumerate}
\item[(a)] For every $0\le M<\infty$, set
\[
 X_M=\{u\in BV(\Omega):\|u\|_{L^\infty(\Omega)}\le M\}.
\]
The restrictions $\mathcal E_s|_{X_M}$ sequentially Gamma-converge to
$\mathcal E_\infty|_{X_M}$ in the $L^1(\Omega)$ topology.
More precisely, if $u_m,u\in X_M$ and $u_m\to u$ in $L^1(\Omega)$, then
\[
 \mathcal E_\infty(u)\le\varliminf_{m\to\infty}\mathcal E_{s_m}(u_m).
\]
For every $u\in X_M$, the constant sequence $w_m=u$ is a recovery
sequence: $\mathcal E_{s_m}(u)\to\mathcal E_\infty(u)$.
\item[(b)] On all of $BV(\Omega)$ these energies sequentially
Gamma-converge in the weak$^*$ $BV$ topology. The liminf inequality
holds whenever $u_m\rightharpoonup^*u$ in $BV(\Omega)$, and the
constant sequence $w_m=u$ is a recovery sequence for every
$u\in BV(\Omega)$. No uniform $L^\infty$ bound is imposed in (b).
\end{enumerate}
\end{thm}
\begin{proof}
For (a), the liminf assertion is immediate if the liminf is infinite.
Otherwise, pass to a subsequence realizing its finite value $L$ and
fix $r>0$. Since $s_m\ge r$ for all sufficiently large $m$, monotonicity
gives a uniform bound for $TV_{K_r}(u_m)$ along this tail.
Proposition~\ref{PCom}, with the uniform $L^\infty$ bound, gives a
further weak$^*$ $BV$ convergent subsequence whose limit is $u$ by
the assumed $L^1$ convergence. Proposition~\ref{PLS} yields
\[
 \mathcal E_r(u)\le\varliminf_{m\to\infty}\mathcal E_r(u_m)
 \le\varliminf_{m\to\infty}\mathcal E_{s_m}(u_m)=L
\]
along this subsequence. The same argument for (b) applies
Proposition~\ref{PLS} directly to the given weak$^*$ convergent sequence;
neither compactness nor an $L^\infty$ bound is needed.

For fixed $u\in BV(\Omega)$, the non-jump term
$s|Du|(\Omega\setminus J_u)$ increases to zero if this variation vanishes
and to $+\infty$ otherwise. On $J_u$, (KM) and monotone convergence give
\[
 \int_{J_u}sK_s(|u^+-u^-|)\,d\mathcal H^{n-1}
 \uparrow C_P\mathcal H^{n-1}(J_u).
\]
Thus $\mathcal E_s(u)\uparrow\mathcal E_\infty(u)$, including infinite
values. Sending $r\to\infty$ proves both liminf inequalities, and taking
$w_m=u$ proves recovery on each of the stated domains.
\end{proof}
\begin{rem} \label{RCa}
It is known that $\mathcal{E}_\infty(u)<\infty$ for $u\in BV_{loc}(\Omega)\cap L^\infty(\Omega)$, is equivalent to saying that $u$ is a piecewise constant function (with possibly infinitely many values, based on a Caccioppoli partition of $\Omega$) (\cite[Theorem~4.23]{AFP}).
 In one-dimensional setting, this is equilivalent to saying that $u$ is a piecewise constant function with finitely many jumps (\cite[Proposition~3.52]{AFP}).
\end{rem}

\subsection{Limit of KWC energies} \label{SSK} 
We next recall several properties of KWC energy.
 To avoid technical difficulty, we consider only one dimensional setting.
 Let $I=(a,b)$ denote a bounded open interval.
 Throughout this subsection, the functionals are considered on $BV(I)$,
endowed with the topology induced by $L^1(I)$.
 For potential $F=F(\xi)$ we assume
\begin{enumerate}
\item[(F1)] $F\in C(\mathbb{R})$ takes the only minimum $0$ at $\xi=1$;
\item[(F2)] $\varliminf_{|\xi|\to\infty}F(\xi)>0$.
\end{enumerate}
We set
\[
    G(\xi)=\left|\int_1^\xi \sqrt{F(\sigma)}\,d\sigma\right|, \quad
    C_P:=2G(0)=2\int_0^1\sqrt{F(\sigma)}\,d\sigma.
\]
By (F1), $C_P$ is positive and finite.
 For $\varepsilon,s>0$, we recall the KWC energy defined by \eqref{EIKWC} and \eqref{EIMM}.
 We set
\[
    \mathcal{E}_s^\varepsilon(u)
    :=\inf_{v\in H^1(I)}E_{\mathrm{KWC}}^{\varepsilon,s}(u,v), \quad
    u\in BV(I).
\]
We are interested in Gamma limit of $\mathcal{E}_s^\varepsilon$ as $\varepsilon\downarrow0$, $s\uparrow\infty$ and would like to conclude that its limit is $\mathcal{E}_\infty$, i.e., the Potts energy with $\lambda=0$.

For this purpose, we use the graph compactness, graph-liminf and
fixed-$u$ recovery results of \cite{GOU}, with the positive-part
correction in \cite[Remark~4(iii)]{GOSU}.
For the interior defects in \eqref{EIXi}, the single-well limit is
\[
 E_{\mathrm{sMM}}^0(\Xi;I)
 =2\sum_{x\in\Sigma}\{G(\xi^-(x))+G(\xi^+(x))\}.
\]
The full graph limit on $\bar I$ also includes nonnegative boundary
contributions. Its interior part in the KWC energy is \eqref{EIGL}.
The graph-liminf and recovery results use (F1), (F2), $L^1$ convergence
for $u$ and graph convergence for $v$.

For fixed $u\in BV(I)$, defects in $\Sigma\setminus J_u$ contribute
only nonnegative single-well energy and may be removed, since the
non-jump variation has no atoms. At a jump, setting the upper endpoint
to $1$ removes its cost. Replacing a negative lower endpoint by $0$
does not increase either the positive-part term or $G$, so it suffices
to take $\Xi(x)=[\eta_x,1]$ with $0\le\eta_x\le1$. Consequently,
\[
\begin{aligned}
 \inf_\Xi E_{\mathrm{KWC}}^{0,s}(u,\Xi)
 ={}&s\int_{I\setminus J_u}d|Du|\\
 &+\sum_{x\in J_u}\min_{0\le\eta\le1}
       \{s\eta^2|[u](x)|+2G(\eta)\}\\
 ={}&sTV_{K_s}(u),
\end{aligned}
\]
where, equivalently to \eqref{EIKD},
\begin{equation} \label{EDefK}
 K_s(\rho):=\min_{0\le\eta\le1}
       \{\eta^2\rho+2G(\eta)/s\}.
\end{equation}
Each minimum is attained. For countably many jumps $x_j$, comparison
with $\eta=1$ gives $2G(\eta_j)\le s|[u](x_j)|$.
Since $\sum_j|[u](x_j)|<\infty$ and $G$ vanishes only at $1$,
$\eta_j\to1$. Thus these intervals, with $\Xi=\{1\}$ elsewhere,
form an admissible closed graph on $\bar I$ with no boundary defects.
This is a choice of recovery candidate, not a Dirichlet condition
on $v$ in the original minimization problem.
We recall properties of $K_s$ defined by \eqref{EDefK}; see \cite[Theorem~5.5]{GKKOS}.
\begin{lem} \label{LPrK}
Assume that (F1) and that $F'<0$ in $(0,1)$.
 If $F$ satisfies
\[
    \varlimsup_{\rho\uparrow1}\frac{-F'(\rho)}{\sqrt{F(\rho)}}<\infty,
\]
then $K_s$ satisfies (K1), (K2w), (K3).
 Moreover,
\[
    \lim_{\rho\to\infty}K_s(\rho)=2G(0)/s
\]
and $K_s\in C[0,\infty)$ is concave and strictly increasing.
\end{lem}
 Our example
\[
    F(v)=a^2(v-1)^2,
    \quad a>0
\]
satisfies the assumption on $F$ of Lemma~\ref{LPrK}.
 In this case,
\[
    K_s(\rho)=\frac{\rho}{1+\rho s/a}
\]
since
\[
    G(\xi)=a(\xi-1)^2/2.
\]
To prove the Gamma convergence of $\mathcal{E}_s^\varepsilon$ to $sTV_{K_s}$ we need some compactness.
 We assume some coerciveness for $F$ which is stronger than (F2)
\begin{enumerate}
    \item[(F2$'$)] There are positive constants $c_1$ and $c_2$ such that $F(\xi)\ge c_1\xi^2-c_2$ for $\xi\in\mathbb{R}$.
\end{enumerate}
Our example $F(\xi)=a^2(\xi-1)^2$ trivially satisfies this assumption.
\begin{thm} \label{TGM}
Assume (F1) and (F2$'$), and fix $s>0$.
The functionals $\mathcal E_s^\varepsilon$ Gamma-converge to $sTV_{K_s}$
on $BV(I)$ endowed with the $L^1(I)$ topology as $\varepsilon\to0$.
More precisely, for any $\varepsilon_m>0$ with $\varepsilon_m\to0$ and
any $u_m,u\in BV(I)$ with $u_m\to u$ in $L^1(I)$,
\[
 sTV_{K_s}(u)\le\varliminf_{m\to\infty}
                    \mathcal E_s^{\varepsilon_m}(u_m).
\]
For every fixed $u\in BV(I)$, the constant sequence is a recovery
sequence, and $\mathcal E_s^\varepsilon(u)\to sTV_{K_s}(u)$ as
$\varepsilon\to0$.
\end{thm}
\begin{proof}
Fix any sequence $\varepsilon_m\to0$ with $\varepsilon_m>0$.
For the liminf inequality, let $u_m,u\in BV(I)$ with $u_m\to u$
in $L^1(I)$ and pass to a
subsequence realizing a finite liminf of
$\mathcal E_s^{\varepsilon_m}(u_m)$. Choose minimizing $v_m$ so that
\[
 \mathcal E_s^{\varepsilon_m}(u_m)
 =E_{\mathrm{KWC}}^{\varepsilon_m,s}(u_m,v_m).
\]
The single-well energies are bounded. Under (F2$'$), graph compactness
in \cite{GOU} gives a subsequence converging to a full graph $\bar\Xi$
on $\bar I$. Its restriction $\Xi=\bar\Xi|_I$ has the form \eqref{EIXi};
compactness does not exclude boundary defects of $\bar\Xi$.
The full graph-liminf inequality of \cite{GOU}, with the positive-part
correction of \cite{GOSU}, gives the following bound after discarding
its nonnegative boundary costs:
\[
 sTV_{K_s}(u)\le E_{\mathrm{KWC}}^{0,s}(u,\Xi)
 \le\varliminf_{m\to\infty}\mathcal E_s^{\varepsilon_m}(u_m).
\]
For recovery, fix $u\in BV(I)$ and choose the minimizing graph above,
with no boundary defects. The fixed-$u$ recovery construction in
\cite{GOU} provides $v_m\xrightarrow{g}\Xi$ with
\[
 \lim_{m\to\infty}E_{\mathrm{KWC}}^{\varepsilon_m,s}(u,v_m)
 =sTV_{K_s}(u).
\]
It follows that $\varlimsup_m\mathcal E_s^{\varepsilon_m}(u)
\le sTV_{K_s}(u)$. Together with the liminf inequality and the
arbitrariness of $\varepsilon_m\to0$, this proves
\[
 \lim_{\varepsilon\to0}\mathcal E_s^\varepsilon(u)=sTV_{K_s}(u).
\]
\end{proof}

We next discuss the convergence of $\mathcal{E}_s^\varepsilon$ to $\mathcal{E}_\infty$.
 To construct a suitable recovery sequence we begin with a few elementary facts.
\begin{lem} \label{LCon}
Assume $F$ is continuous and non-negative on $[0,1]$.
 For $\eta>0$ let
\[
    T_\eta:=\int_0^1\frac{d\sigma}{\sqrt{F(\sigma)+\eta}}<\infty.
\]
Then there exists a strictly monotone increasing function $q_\eta\in C^1[0,T_\eta]$ satisfying
\[
    q_\eta(0)=0, \quad
    q_\eta(T_\eta)=1, \quad
    q'_\eta(t)=\sqrt{F\left(q_\eta(t)\right)+\eta}.
\]
Moreover, the constant
\[
    c_\eta:=\int_0^{T_\eta}\left(\frac12(q'_\eta)^2+\frac12 F(q_\eta)\right)\, dt
\]
fulfills
\begin{equation} \label{ERepC}
    c_\eta=\frac12\int_0^1\left(\sqrt{F(\sigma)+\eta}+\frac{F(\sigma)}{\sqrt{F(\sigma)+\eta}}\right)\,d\sigma
\end{equation}
and
\[
    2c_\eta\to C_P=2G(0)=2\int_0^1\sqrt{F(\sigma)}\,d\sigma
    \quad\text{as}\quad \eta\downarrow0. 
\]
\end{lem}
\begin{proof}
The function $q_\eta$ is given as the inverse function of a function $q\mapsto t$ of the form
\[
    t=\int_0^q \frac{d\sigma}{\sqrt{F(\sigma)+\eta}}.
\]
Since $(q'_\eta)^2=F(q_\eta)+\eta$, we observe that
\[
    c_\eta=\int_0^{T_\eta}\left(F\left(q_\eta(t)\right)+\frac{\eta}{2}\right)\, dt.
\]
Since $q_\eta$ is strictly increasing, changing variable of integration by $\sigma=q_\eta(t)$, we get
\[
    c_\eta=\int_0^1\frac{F(\sigma)+\eta/2}{\sqrt{F(\sigma)+\eta}}\, d\sigma.
\]
This can be rewritten in the form of \eqref{ERepC},

If $\eta\in(0,1]$, then
\[
    \sqrt{F(\sigma)+\eta}\le\sqrt{\|F\|_\infty+1}, \quad
    0\le\frac{F(\sigma)}{\sqrt{F(\sigma)+\eta}}\le\sqrt{F(\sigma)+1}.
\]
By Lebesgue's dominated convergence theorem, we observe that
\[
    \lim_{\eta\downarrow0}2c_\eta=2\int_0^1\sqrt{F(\sigma)}\,d\sigma=C_P.
\]
\end{proof}
\begin{lem} \label{LCh}
For $\varepsilon>0$ there is $\eta_\varepsilon\to0$ such that $\varepsilon T_{\eta_\varepsilon}\to0$ as $\varepsilon\downarrow0$.
\end{lem}
\begin{proof}
Let $\eta_k$ be a sequence such that $\eta_k\downarrow0$ as $k\to\infty$.
 Although $T_\eta$ may diverge to infinity, we can choose
$\varepsilon_0=1$ and, successively,
\[
 0<\varepsilon_k\le
 \min\left\{\frac{\varepsilon_{k-1}}2,\frac1k,
             \frac1{kT_{\eta_k}}\right\},\qquad k\ge1.
\]
Then $\varepsilon_k$ is strictly decreasing to zero and
$\varepsilon_kT_{\eta_k}\le1/k$.
We set $\eta_\varepsilon=\eta_k$ for $\varepsilon\in(\varepsilon_{k+1},\varepsilon_k]$.
 Then $\eta_\varepsilon\to0$ and $\varepsilon T_{\eta_k}\le\varepsilon_k T_{\eta_\varepsilon}\le1/k$.
 The proof of Lemma~\ref{LCh} is now complete.
\end{proof}
%
\begin{prop} \label{PRec}
Assume (F1) and fix $s>0$.
 The inequality
\[
    \varlimsup_{\varepsilon\downarrow0}\mathcal{E}_s^\varepsilon(u)\le\mathcal{E}_\infty(u)
\]
holds for every $u\in BV(I)$.
\end{prop}
\begin{proof}
We may assume that $\mathcal{E}_\infty(u)$ is finite.
 By Remark~\ref{RCa} $u$ is a piecewise constant function with finitely many jumps
\[
    J_u=\{a_1,\ldots,a_N\}, \quad
    a_1<\cdots<a_N, \quad
    J_u\subset I.
\]
We take $v_\varepsilon\equiv1$ if $N=0$.
 For $N\ge1$ we take $r$ small so that $(a_i-r,a_i+r)$ is disjoint and contained in $I$.
 For $\varepsilon\in(0,1)$ we take $\eta_\varepsilon$ as in Lemma~\ref{LCh} and set
\[
    \ell_\varepsilon=\varepsilon T_{\eta_\varepsilon}.
\]
By Lemma~\ref{LCh}, $\ell_\varepsilon<r$ for sufficiently small $\varepsilon$,
 We set
\[
    v_\varepsilon(x)=
  \begin{cases}   
    \displaystyle q_{\eta_\varepsilon}\left(\frac{|x-a_i|}{\varepsilon}\right), \quad
    |x-a_i|\le\ell_\varepsilon\ \text{for some}\ i=1,\ldots,N \\
    1, \quad\text{otherwise.}
  \end{cases}
\]
Since $\ell_\varepsilon<r$, the intervals $\left\{x\bigm||x-a_i|\le\ell_\varepsilon\right\}$ ($i=1,\ldots,N$) are disjoint.
 Thus
\[
    E_{\mathrm{sMM}}^\varepsilon(v_\varepsilon)=2Nc_{\eta_\varepsilon}.
\]
Since
\[
    |Du|=\sum_{i=1}^N \left|u(a_i+0)-u(a_i-0)\right|\delta(x-a_i),
\]
we observe that
\[
    \int_I v_\varepsilon^2\, d|Du|
    =\sum_{i=1}^N \left|u(a_i+0)-u(a_i-0)\right|v_\varepsilon(a_i)^2=0
\]
by our choice of $v_\varepsilon$. \KWCRev{Hence}
\[
 s\int_Iv_\varepsilon^2\,d|Du|=0\qquad\text{for every }s>0.
\]
Consequently, for all sufficiently small $\varepsilon$ the same
candidate gives the uniform estimate
\[
 \sup_{s>0}\mathcal E_s^\varepsilon(u)
 \le E_{\mathrm{sMM}}^\varepsilon(v_\varepsilon)
 =2Nc_{\eta_\varepsilon}
 \longrightarrow NC_P=\mathcal E_\infty(u).
\]
This includes $N=0$ with $v_\varepsilon\equiv1$ and proves the asserted
upper bound. If $\mathcal E_\infty(u)=+\infty$, the limsup upper bound
is automatic.
The proof is now complete.
\end{proof}
Let us restate our main theorem (Theorem~\ref{TIM1}) in more general form.
\begin{thm} \label{TMG2}
Assume (F1) and (F2$'$). On $BV(I)$ endowed with the $L^1(I)$ topology,
$\mathcal E_s^\varepsilon$ Gamma-converges to $\mathcal E_\infty$ as
$(\varepsilon,1/s)\to(0,0)$.
In particular, for arbitrary positive sequences $\varepsilon_m\to0$
and $s_m\to\infty$, the liminf inequality holds for every
$u_m,u\in BV(I)$ with $u_m\to u$ in $L^1(I)$, and the constant
sequence $u_m=u$ is a recovery sequence for every $u\in BV(I)$.
Moreover, for every fixed $u\in BV(I)$,
$\mathcal E_s^\varepsilon(u)\to\mathcal E_\infty(u)$ as
$(\varepsilon,1/s)\to(0,0)$.
\end{thm}
\begin{proof}
\begin{enumerate}
\item[(i)] (lower semicontinuity)
 Assume that $u_m\to u$ in $L^1(I)$ ($u_m,u\in BV(I)$) and that $(\varepsilon_m,1/s_m)\to(0,0)$ as $m\to\infty$.
 Fix $r>0$. For all sufficiently large $m$, $s_m\ge r$.
The fixed-$r$ liminf inequality in Theorem~\ref{TGM} and monotonicity
with respect to the coefficient $s$ give
\[
 \mathcal E_r(u)
 \le\varliminf_{m\to\infty}\mathcal E_r^{\varepsilon_m}(u_m)
 \le\varliminf_{m\to\infty}\mathcal E_{s_m}^{\varepsilon_m}(u_m).
\]
To justify the fixed-$u$ limit under (F1), for $\rho>0$ write
\[
 \Phi_r(\rho):=rK_r(\rho)
 =\min_{0\le\eta\le1}\{r\rho\eta^2+2G(\eta)\},
 \qquad C_P=2G(0).
\]
Each candidate cost is non-decreasing in $r$, and comparison with
$\eta=0$ gives $\Phi_r(\rho)\le C_P$. Any minimizer $\eta_r$ satisfies
\[
 r\rho\eta_r^2\le C_P,\qquad
 \KWCRev{0\le\eta_r\le\sqrt{\frac{C_P}{r\rho}}\longrightarrow0
 \quad(r\to\infty,\ \rho>0\text{ fixed}).}
\]
\KWCRev{By continuity, $2G(\eta_r)\to2G(0)=C_P$. The bounds}
\[
 2G(\eta_r)\le\Phi_r(\rho)\le C_P
\]
\KWCRev{therefore give $\Phi_r(\rho)\to C_P$ by the squeeze theorem.
Together with monotonicity in $r$, this yields $\Phi_r(\rho)\uparrow C_P$.}
At $\rho=0$, $\Phi_r(0)=0$. For every fixed $u\in BV(I)$, the
non-jump term is $r|Du|(I\setminus J_u)$, which tends to $+\infty$
if this variation is positive and is zero otherwise. Monotone
convergence on $J_u$ now gives
$\mathcal E_r(u)\uparrow\mathcal E_\infty(u)$, including infinite values.
The additional differential assumptions of Lemma~\ref{LPrK} are not
needed here. Hence
\[
 \mathcal E_\infty(u)
 \le\varliminf_{m\to\infty}\mathcal E_{s_m}^{\varepsilon_m}(u_m).
\]
This uses the fixed-$u$ limit, not an $L^\infty$-bounded recovery
assertion from Theorem~\ref{TMC1}.
\item[(i\hspace{-0.1em}i)] (recovery sequence)
Fix $u\in BV(I)$. If $\mathcal E_\infty(u)<\infty$, the recovery
candidate in Proposition~\ref{PRec} is independent of $s$ and its
upper bound holds uniformly for all $s>0$. If
$\mathcal E_\infty(u)=+\infty$, the upper bound is automatic.
Thus, without exchanging two separate limits, we have
\[
    \varlimsup_{\substack{\varepsilon\downarrow0\\s\to\infty}}\mathcal{E}_s^\varepsilon(u)\le\mathcal{E}_\infty(u).
\]
By (i) we see that
\[
    \mathcal{E}_\infty(u)
    \le\varliminf_{\substack{\varepsilon\downarrow0\\s\to\infty}}\mathcal{E}_s^\varepsilon(u).
\]
We now conclude that $\mathcal{E}_s^\varepsilon(u)\to\mathcal{E}_\infty(u)$.
 This says that we may take a recovery sequence $u_{\varepsilon,s}$ of $u$ just as $u_{\varepsilon,s}=u$.
\end{enumerate}
\end{proof}

\section{Gradient-flow computations toward Potts minimization}\label{SR}
\setlength{\tabcolsep}{4pt}

The static approximation in Section~\ref{SCE} leaves open which states a dissipative computation selects at finite parameters. We examine preparation, relative relaxation and time resolution for the quadratic well $F(v)=a^2(v-1)^2$. KWC endpoints are numerical stationary candidates; an explicit competitor with lower value of the same KWC energy disproves their global minimality. Discrete-global Potts references provide a separate comparison of partitions and levels.

\subsection{Discretization and numerical method}\label{sec:discrete}
On $I=(-\ell,\ell)$ let $x_j=-\ell+jh$, $h=2\ell/N$. The vectors $u,g\in\mathbb R^N$ are constant on cells $(x_{i-1},x_i)$, while $v\in\mathbb R^{N+1}$ is reconstructed continuously and affinely between vertices. Data are sampled at cell centres; on the aligned constant or affine pieces used here, these samples equal cell averages. Consequently continuum fidelity equals sampled-data fidelity plus the constant $\lambda\int_I|g-g_h|^2/2$. Reported energies use $g_h$.

Write $Du=(u_{i+1}-u_i)_{i=1}^{N-1}$ and $Bv=(v_i-v_{i-1})_{i=1}^N$, without factors $1/h$. Set $M_u=hI_N$, $M_v=\operatorname{diag}(m_0,\ldots,m_N)$, where $m_0=m_N=h/2$ and $m_j=h$ for $1\le j<N$ and $\|z\|_M^2=z^\top Mz$. The discrete finite-width energy, including fidelity, is
\begin{equation}\label{eq:discrete-sums}
\begin{split}
 E_h^{\varepsilon,s}(u,v)={}&\frac{\lambda h}{2}\KWCRev{\sum_{i=1}^{N}}(u_i-g_i)^2+s\sum_{i=1}^{N-1}v_i^2|(Du)_i|\\
 &+\frac{\varepsilon}{2h}\sum_{i=1}^N(v_i-v_{i-1})^2
 +\frac{a^2}{2\varepsilon}\sum_{j=0}^Nm_j(v_j-1)^2.
\end{split}
\end{equation}
The jump and phase-gradient terms are exact for these reconstructions; only the well uses lumped quadrature. There is no $h$ in the jump term because $Du_h$ consists of point masses. All phase values are free, without clipping or prescribed endpoint values; the natural boundary equations use the half masses. The exterior $u$ flux is zero.

\KWCRev{To express the fixed-$u$ phase minimizer and the implicit $v$-update as linear systems, we suppress the fixed parameters and put}
\[
 A=\frac\varepsilon h B^\top B+\frac{a^2}\varepsilon M_v,\qquad
 W(u)=\operatorname{diag}(0,s|Du|,0),\qquad H(u)=A+2W(u).
\]
Then $E_h=\lambda\|u-g\|_{M_u}^2/2+v^\top W(u)v+(v-\mathbf1)^\top A(v-\mathbf1)/2$. The matrix $H(u)$ is positive definite since $a^2M_v/\varepsilon>0$, so the fixed-$u$ phase minimizer is unique:
\begin{equation}\label{eq:vstar-rv}
\begin{gathered}
 v_h^*(u):=\mathop{\rm argmin}_v E_h(u,v),\qquad H(u)v_h^*(u)=A\mathbf1,\qquad
 \overline E_h(u):=E_h(u,v_h^*(u)),\\
 E_h(u,v)-\overline E_h(u)=\frac12(v-v_h^*(u))^\top H(u)(v-v_h^*(u))\ge0.
\end{gathered}
\end{equation}
The last identity follows by completing the square. This minimization over $v$ alone is distinct from a time update and does not minimize over $u$.

\KWCRev{We write the spatial analogue of \eqref{EIEK} and its time updates for general positive inverse mobilities $\tau_u,\tau_v$. All reported computations set $\tau_u=1$ and vary $\tau_v$. The semidiscrete system is}
\begin{equation}\label{eq:semidiscrete}
\begin{split}
 \tau_uM_u\dot u+\lambda M_u(u-g)+D^\top p&=0,\qquad p_i\in sv_i^2\operatorname{Sign}((Du)_i),\\
 \tau_vM_v\dot v+H(u)v-A\mathbf1&=0,\qquad \operatorname{Sign}(0)=[-1,1].
\end{split}
\end{equation}
One time step performs each proximal minimization once:
\begin{equation}\label{eq:block-scheme}
\begin{split}
 u^{n+1}&=\mathop{\rm argmin}_u\left\{E_h(u,v^n)+\frac{\tau_u}{2\Delta t}\|u-u^n\|_{M_u}^2\right\},\\
 v^{n+1}&=\mathop{\rm argmin}_v\left\{E_h(u^{n+1},v)+\frac{\tau_v}{2\Delta t}\|v-v^n\|_{M_v}^2\right\}.
\end{split}
\end{equation}
At fixed spatial operator, larger $\tau_v$ slows the phase response; its rates also depend on $H$ and $M_v$. Completing the square in the first objective gives the weighted-TV problem
\begin{equation}\label{eq:u-primal}
 u^{n+1}=\mathop{\rm argmin}_u\left\{\frac q2\|u-f^n\|_{\ell^2}^2+\sum_iw_i^n|(Du)_i|\right\},
\end{equation}
\KWCRev{The Euclidean norm is used here, with $D\in\mathbb R^{(N-1)\times N}$ and coefficients}
\[
 f^n=\frac{\tau_u u^n/\Delta t+\lambda g}{\tau_u/\Delta t+\lambda},\qquad
 q=h\left(\frac{\tau_u}{\Delta t}+\lambda\right)\KWCRev{>0},\qquad w_i^n=s(v_i^n)^2.
\]
\KWCRev{Define the weighted-TV objective in \eqref{eq:u-primal} by}
\[
\KWCRev{P^n(u):=\frac q2\|u-f^n\|_2^2+\sum_{i=1}^{N-1}w_i^n|(Du)_i|,
\qquad u\in\mathbb R^N.}
\]
\KWCRev{It differs from the proximal objective $\mathcal P_u^n$ defined below only by an additive constant independent of $u$. Put $\mathcal G(z)=\sum_iw_i^n|z_i|$ and $\mathcal B=\{p\in\mathbb R^{N-1}:|p_i|\le w_i^n\}$, a nonempty compact convex box even when some weights vanish. For $L(u,p)=q\|u-f^n\|_2^2/2+p^\top Du$, the support identity gives $P^n(u)=\max_{p\in\mathcal B}L(u,p)$. Since $q>0$, $P^n$ is coercive and strongly convex, with a unique minimizer $u_*$. The convex chain rule applies because $\mathcal G$ is finite and continuous everywhere, so some $p_*\in\partial\mathcal G(Du_*)\subset\mathcal B$ satisfies}
\[
\KWCRev{q(u_*-f^n)+D^\top p_*=0,\qquad p_*^\top Du_*=\mathcal G(Du_*).}
\]
\KWCRev{As $L$ is continuous and strongly convex in $u$ and affine in $p$, these identities give the saddle inequalities and hence}
\[
\KWCRev{\begin{gathered}
 L(u_*,p)\le L(u_*,p_*)\le L(u,p_*)\quad(u\in\mathbb R^N,\ p\in\mathcal B),\\
 \min_{u\in\mathbb R^N}\max_{p\in\mathcal B}L(u,p)
 =\max_{p\in\mathcal B}\min_{u\in\mathbb R^N}L(u,p).
\end{gathered}}
\]
\KWCRev{Minimizing $L(u,p)$ in $u$ gives}
\[
\KWCRev{\begin{gathered}
 u(p)=f^n-q^{-1}D^\top p,\\
 \min_u L(u,p)=Q(p)=p^\top Df^n-\frac1{2q}\|D^\top p\|_2^2.
\end{gathered}}
\]
\KWCRev{With $Q$ normalized as in Appendix~\ref{app:gap}, maximizing it over the box yields}
\begin{equation}\label{eq:u-dual}
\begin{split}
 p_{\rm step}^{n+1}&\KWCRev{=\mathop{\rm argmax}_{|p_i|\le w_i^n}Q(p)}\\
 &\KWCRev{=}\mathop{\rm argmin}_{|p_i|\le w_i^n}
 \left\{\frac12p^\top DD^\top p-q\,p^\top Df^n\right\},\\
 u^{n+1}&=f^n-q^{-1}D^\top p_{\rm step}^{n+1}.
\end{split}
\end{equation}
\KWCRev{The quadratic objective is $-qQ(p)$; since $q>0$, the two optimizations have the same solution.} \KWCRev{For the dual formulation of TV minimization, see \cite{Cha04}. We solve the box-constrained quadratic problem by a feasible active-set method, following the standard convex-QP strategy in \cite[Section~16.5]{NW06}: solve on the free variables, step to a blocking bound if necessary, and release a bound with a wrong-sign multiplier. This is distinct from Chambolle's projection iteration. Our banded solves, bound handling, tolerances and unscaled primal--dual gap are specified in Appendix~\ref{app:gap}; $|\cdot|$ is not smoothed.} The phase update is the tridiagonal solve
\begin{equation}\label{eq:v-update}
 \left(H(u^{n+1})+\frac{\tau_v}{\Delta t} M_v\right)v^{n+1}
 =A\mathbf1+\frac{\tau_v}{\Delta t} M_vv^n.
\end{equation}
There is no further alternation within a step.

\begin{prop}[Discrete dissipation]\label{prop:dissipation}
For fixed parameters and exact subproblem solutions,
\begin{equation}\label{eq:discrete-dissipation}
 E_h(u^{n+1},v^{n+1})+\frac{\tau_u}{2\Delta t}\|u^{n+1}-u^n\|_{M_u}^2
 +\frac{\tau_v}{2\Delta t}\|v^{n+1}-v^n\|_{M_v}^2\le E_h(u^n,v^n).
\end{equation}
\end{prop}
\begin{proof}
Using the previous value as competitor in each minimization gives
\begin{align*}
 E_h(u^{n+1},v^n)+\frac{\tau_u}{2\Delta t}\|u^{n+1}-u^n\|_{M_u}^2&\le E_h(u^n,v^n),\\
 E_h(u^{n+1},v^{n+1})+\frac{\tau_v}{2\Delta t}\|v^{n+1}-v^n\|_{M_v}^2&\le E_h(u^{n+1},v^n).
\end{align*}
Adding proves the claim.
\end{proof}
\KWCRev{For inexact solves, define the proximal objectives and their errors by}
\[
\KWCRev{\begin{aligned}
 \mathcal P_u^n(u)&=E_h(u,v^n)+\frac{\tau_u}{2\Delta t}\|u-u^n\|_{M_u}^2,\\
 \mathcal P_v^n(v)&=E_h(u^{n+1},v)+\frac{\tau_v}{2\Delta t}\|v-v^n\|_{M_v}^2,\\
 \eta_u^n&=\mathcal P_u^n(u^{n+1})-\min_u\mathcal P_u^n(u)\ge0,\\
 \eta_v^n&=\mathcal P_v^n(v^{n+1})-\min_v\mathcal P_v^n(v)\ge0.
\end{aligned}}
\]
\KWCRev{These theoretical objective suboptimalities (in energy units) vanish for exact solves; otherwise their sum is added to the right-hand side of \eqref{eq:discrete-dissipation}. They differ from the recorded residuals and the jump threshold $\eta=0.1$; certified bounds for both are not reported.} The recorded signed dissipation defect is left minus right in \eqref{eq:discrete-dissipation}; it is not itself a subproblem error bound.

\KWCRev{The three fluxes have distinct roles. The \emph{time-update flux} $p_{\rm step}^{n+1}$ solves the TV dual problem \eqref{eq:u-dual}.}

\KWCRev{The \emph{diagnostic flux} $p_{\rm diag}$ is returned with $z$ by an independent TV-resolvent solve at the current $(u,v)$, using $f=(u+\lambda g)/(1+\lambda)$, $q=h(1+\lambda)$ and $w_i=sv_i^2$. Its identity}
\[
 \lambda(u-g)+M_u^{-1}D^\top p_{\rm diag}=(1+\lambda)(u-z)
\]
\KWCRev{defines the resolvent residual. The feasible $p_{\rm diag}$ is a subgradient of the weighted TV term at $Dz$, not generally at $Du$.}

\KWCRev{The \emph{stationary candidate flux} $(p_{\rm stat})_i=\lambda h\sum_{k=1}^i(u_k-g_k)$ solves the first $N-1$ stationary fidelity equations; the last additionally requires zero mean defect. This definition guarantees neither box feasibility nor complementarity. These distinct fluxes must not be combined to certify the full stationarity, box feasibility and complementarity conditions.}

\KWCRev{The termination time horizon $T_{\rm cap}$ allows at most $N_{\max}=\operatorname{round}(T_{\rm cap}/\Delta t)$ steps. In the reported runs $T_{\rm cap}=20$, separately for each continuation stage. After at least ten steps, convergence stopping requires all three strict inequalities in Table~\ref{tab:stopping}; otherwise the run ends at the cap, which alone certifies neither convergence nor stationarity. The box excess and mean defect are recorded only.}

\begin{table}[!htbp]
\centering\small
\caption{Diagnostics at the current pair; mass norms have no normalization by domain length. \protect\KWCRev{Only the first three rows enter the stopping rule defined above.}}\label{tab:stopping}
\begin{tabular}{lll}\toprule
Quantity & Definition & \KWCRev{Stopping rule}\\\midrule
$r_u$ & $(1+\lambda)\|u-z\|_{M_u}$ & $<2\cdot10^{-6}$\\
$r_v$ & $\|M_v^{-1}(H(u)v-A\mathbf1)\|_{M_v}$ & $<2\cdot10^{-6}$\\
$c_{\rm stat}$ & $\max_i\bigl|w_i|(Du)_i|-(p_{\rm stat})_i(Du)_i\bigr|$ & $<10^{-8}$\\
$b_{\rm stat}$ & $\max_i(|(p_{\rm stat})_i|-w_i)_+$ & recorded only\\
$m_{\rm stat}$ & $|\lambda h\sum_i(u_i-g_i)|$ & recorded only\\\bottomrule
\end{tabular}
\end{table}

The exact jump set $J_h^{\rm exact}(u)=\{i:(Du)_i\ne0\}$ defines the discrete Potts penalty. The diagnostic set $J_{h,\eta}^{\rm obs}(u)=\{i:|(Du)_i|>\eta\}$ uses $\eta=0.1$, with finite threshold checks in Section~\ref{sec:static}. Neither is the native cut set of a Mumford--Shah (MS) partition.
\FloatBarrier

\subsection{Relative relaxation and initial preparation}\label{sec:relaxation}
For the two-step benchmark define
\begin{equation}\label{eq:two-step-data}
 g(x)=\begin{cases}0,&-\ell<x<0,\\\rho,&0<x<\ell,\end{cases}
 \qquad u_d(x)=\begin{cases}(\rho-d)/2,&-\ell<x<0,\\(\rho+d)/2,&0<x<\ell.\end{cases}
\end{equation}
\KWCRev{For $0\le d\le\rho$ and even $N$, the central vertex is $x_{N/2}=0$. Let $e_*\in\mathbb R^{N+1}$ be its standard basis vector, with $(e_*)_j=\delta_{j,N/2}$ for $j=0,\ldots,N$. Put} $y=A^{-1}e_*$, $G=e_*^\top y$ and $A_{\rm eff}=(2G)^{-1}$. \KWCRev{Since $W(u_d)=sd\,e_*e_*^\top$, the fixed-$u$ optimality condition \eqref{eq:vstar-rv} gives}
\[
 (A+2sd\,e_*e_*^\top )v=A\mathbf1,\qquad
 v_h^*(u_d)=\mathbf1-\frac{2sd}{1+2sdG}y.
\]
\KWCRev{The solution follows by direct substitution using $Ay=e_*$ and $e_*^\top\mathbf1=1$, not from the time update \eqref{eq:v-update}. Its regularization energy is}
\[
\KWCRev{\min_v\left\{sd(e_*^\top v)^2+\tfrac12(v-\mathbf1)^\top A(v-\mathbf1)\right\}
 =\frac{sd}{1+2sdG}=\frac{A_{\rm eff}sd}{A_{\rm eff}+sd}.}
\]
\KWCRev{Adding the fidelity for $u_d$ gives}
\begin{equation}\label{eq:two-step-grid-reference}
 J_h^{(2)}(d):=\overline E_h(u_d)=\frac{\lambda\ell}{4}(\rho-d)^2+\frac{A_{\rm eff}sd}{A_{\rm eff}+sd}.
\end{equation}
When there are two interior stationary roots, $d_+$ is the larger root of $\lambda\ell(\rho-d)(A_{\rm eff}+sd)^2/2-A_{\rm eff}^2s=0$. This restricts $u$ to two constants; it is not a global finite-width reduction. The grid coefficient $A_{\rm eff}$, continuum finite-width coefficient $a\tanh(a\ell/\varepsilon)$, and sharp coefficient $a$ are distinct.

Take $a=\ell=\rho=1$, $\lambda=3.5$, $\varepsilon=0.04$, $N=400$, $s=10$, $T_{\rm cap}=20$ and $u^0=u_{0.2}$, so $A_{\rm eff}\simeq1.001951221$ and $d_+\simeq0.947764459$. \KWCRev{Here $T_{\rm cap}$ is the horizon defined in Section~\ref{sec:discrete}, and $u_{0.2}$ means $u_d$ in \eqref{eq:two-step-data} with $d=0.2$: at $\rho=1$ its left and right values are $0.4$ and $0.6$.} Table~\ref{tab:two-step-selection} compares six conditions. The discrete Potts minimizer is the constant $1/2$, with energy $0.875$.

\begin{table}[!htbp]
\centering\small
\caption{Two-step endpoint contrast and the representative step, separated from the scope of time refinement. All six use $u^0=u_{0.2}$.}\label{tab:two-step-selection}
\begin{tabular}{llrrl}\toprule
Phase start & $\tau_v$ & Contrast & $\Delta t$ & Tested steps\\\midrule
$\mathbf1$ & $0.04$ & $d_+$ &0.0003125&4\\
$\mathbf1$ & $1$ &0&0.000625&2\\
$\mathbf1$ & $25$ &0&0.00125&2\\
$v_h^*(u^0)$ & $0.04$ &$d_+$&0.0025&baseline only\\
$v_h^*(u^0)$ & $1$ &$d_+$&0.000625&2\\
$v_h^*(u^0)$ & $25$ &$d_+$&0.0025&baseline only\\\bottomrule
\end{tabular}
\end{table}

\FloatBarrier
\paragraph*{Multijump selection.}
For a multijump test on $(-1,1)$, let $g$ take successive values $0,1.3,0.5,1.65,0.2$ on the intervals separated by $-0.6,-0.1,0.3,0.7$. Set $a=1$, $\lambda=10$. Dynamic programming over all cell partitions solves
\begin{equation}\label{eq:potts-dp}
 \min_{u\in\mathbb R^N}E_{P,h}(u),\qquad E_{P,h}(u)=a\#J_h^{\rm exact}(u)+\frac\lambda2\|u-g\|_{M_u}^2.
\end{equation}
For cells $k+1,\ldots,j$, let $\bar g_{k:j}$ be their mean and $C(k,j)=\lambda h\sum_{i=k+1}^j(g_i-\bar g_{k:j})^2/2$. The partition recursion with cut cost $\gamma$ is
\begin{equation}\label{eq:bellman}
 V(0)=-\gamma,\qquad V(j)=\min_{0\le k<j}\{V(k)+\gamma+C(k,j)\}.
\end{equation}
For Potts, $\gamma=a_P=a$; the initialization charges cuts rather than segments. Prefix sums evaluate $C$, with tiny negative roundoff values clipped to zero. The first minimizing predecessor in a floating-point tie is selected; backtracking recovers the partition. This takes $O(N^2)$ time and $O(N)$ auxiliary memory; see also \cite{WDS14,SKW19}. On $N=400,800$ the solution $u_P$ has levels $0,151/130,1/5$, cuts $-0.6,0.7$ and energy $3.400384615$.

\begin{figure}[!htbp]
\centering\includegraphics[width=\textwidth]{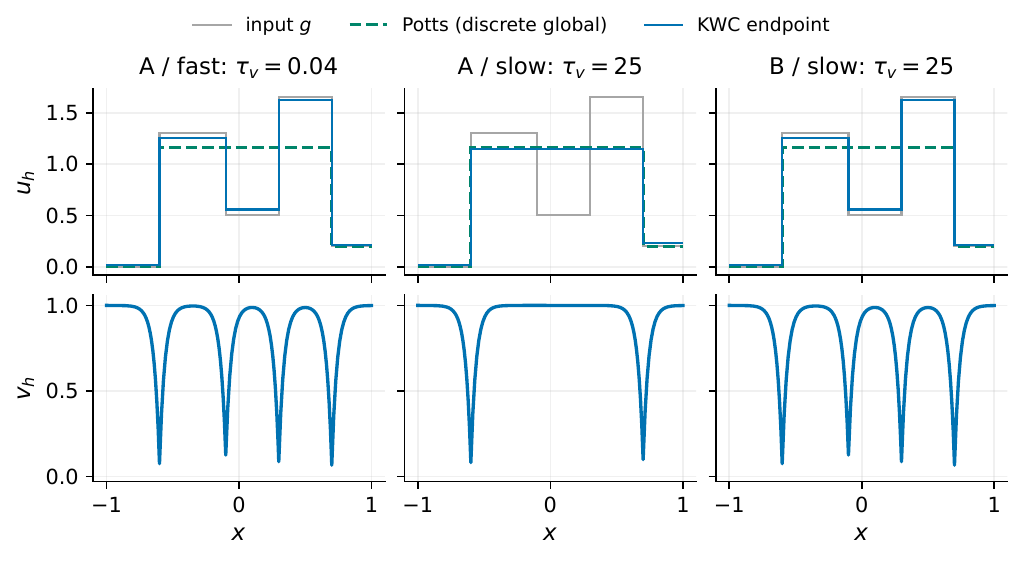}
\caption{Multijump selection at $\varepsilon=0.04$, $s=10$, $N=400$, $\lambda=10$, $a=1$, $\Delta t=0.00125$. Top: cellwise constant $u$, input and discrete-global $u_P$; bottom: continuous piecewise affine $v$. A/fast, A/slow and B/slow stop at $T=1.84000,12.53500,8.64500$. \protect\KWCRev{The columns are A/fast, A/slow and B/slow. A: $u^0=g$, $v^0=\mathbf1$ (unprepared); B: $u^0=g$, $v^0=v_h^*(g)$ (equilibrium phase preparation). Fast/slow mean $\tau_v=0.04/25$, with $\tau_u=1$ (relative phase relaxation).}}\label{fig:multijump}
\end{figure}

For KWC set $\varepsilon=0.04$, $s=10$, $u^0=g$, and define A by $v^0=\mathbf1$, B by $v^0=v_h^*(g)$. Fast and slow mean $\tau_v=0.04,25$. Figure~\ref{fig:multijump} and Table~\ref{tab:selection} show how both choices affect selection. All displayed runs satisfy Table~\ref{tab:stopping}, \KWCRev{with $T_{\rm cap}=20$ for each run.}

\begin{table}[!htbp]
\centering\small
\caption{Multijump results at the base step $\Delta t_0=0.00125$, $N=400$. All rows also have $\Delta t_0/2,\Delta t_0/4$ checks; only the A cases have $N=800$ at $\Delta t_0/2$. The gap is $E_h(u_{\rm end},v_{\rm end})-\overline E_h(u_P)$, with the same KWC competitor $\overline E_h(u_P)=3.230167676$.}\label{tab:selection}
\begin{tabular}{lrrrr}\toprule
Case & $\#J_{h,0.1}^{\rm obs}$ & $\|u_{\rm end}-u_P\|_{M_u}$ & $E_h(u_{\rm end},v_{\rm end})$ & Gap\\\midrule
A/fast&4&0.484530&3.668095167&$+0.437927491$\\
A/slow&2&0.025064&3.227255477&$-0.002912199$\\
B/slow&4&0.484530&3.668095167&$+0.437927491$\\\bottomrule
\end{tabular}
\end{table}

A/slow selects the Potts partition with biased levels. The positive gaps for the four-interface states exceed evaluation roundoff by many orders and rule out global KWC minimality; a small stationarity residual is not an energy-error bound. The negative gap for A/slow gives no global certificate. B/fast and both unit-mobility cases retained four interfaces at the base step only; B/slow has no finer-grid check. \KWCRev{At the same slow coefficient $\tau_v=25$, A/slow has two interfaces whereas B/slow has four. In this experiment, replacing $v^0=\mathbf1$ by $v_h^*(g)$ therefore does not bring the endpoint closer to the Potts-optimal partition.}
\FloatBarrier

\subsection{Continuation and temporal resolution}\label{sec:time}
Start the two-step continuation at $(u_{d_+(5)},v_h^*(u_{d_+(5)}))$, where $d_+(5)\simeq0.906327695$. Run stages $s=5,6,7,8,9,10$ with $\tau_v=1$, $\Delta t=0.0025$ and \KWCRev{$T_{\rm cap}=20$ per stage,} carrying both $u,v$ forward without re-equilibrating $v$. Other parameters are those of the two-step benchmark. All stages stop by the stated rule. At $s=10$ the contrast is $0.947764459$ and energy $0.908542428$, above the constant competitor's $0.875$: continuation retains a nonglobal state. Dissipation holds within a fixed-$s$ stage, not across changes of objective.

Time resolution also changes selection. For the unprepared two-step start with $s=10$, $\tau_v=0.04$, $\Delta t=0.0025$ gives extinction, whereas steps $0.00125,0.000625,0.0003125$ retain $d_+$. An independent \KWCRev{backward differentiation formula (BDF) integration} supports positive selection within the symmetric class of the \emph{same semidiscrete system}. Appendix~\ref{app:references} gives its equations, admissibility conditions and tolerance comparison. This reference does not test asymmetric multijump flow or continuum spatial convergence.

\begin{figure}[!htbp]
\centering\includegraphics[width=\textwidth]{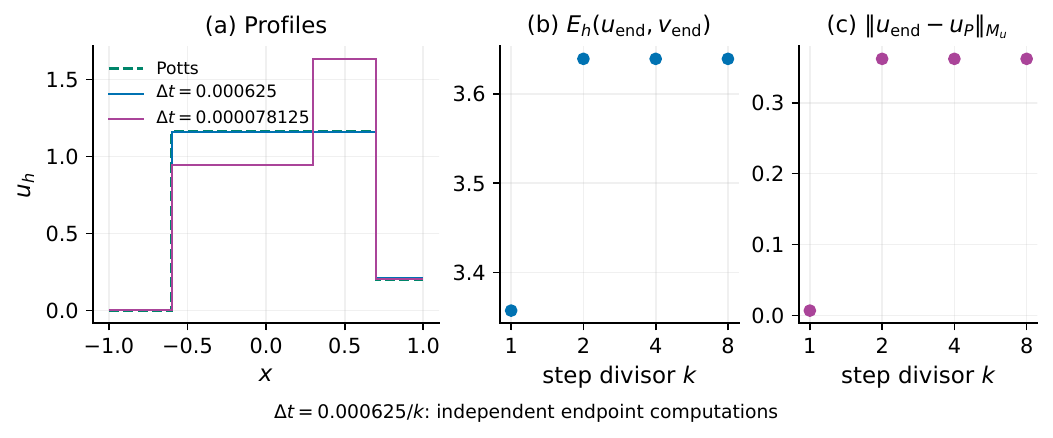}
\caption{Multijump A/slow at $s=40$, $\varepsilon=0.04$, $N=400$, $\tau_v=25$. (a) Endpoints at $\Delta t=0.000625,0.000078125$ and $u_P$. (b) KWC endpoint energy and (c) distance to $u_P$ at step divisors $k=1,2,4,8$. Each marker is a separate stopped run, not a point along a time trajectory.}\label{fig:time-selection}
\end{figure}

For multijump A/slow at $s=40$, fix $\varepsilon=0.04$, $N=400$, $\tau_v=25$ and use $\Delta t=0.000625/k$, $k=1,2,4,8$. All runs satisfy the stopping rule before \KWCRev{$T_{\rm cap}=20$ for each run.} Figure~\ref{fig:time-selection} separates energy from temporal agreement: the coarsest step selects two interfaces at $-0.6,0.7$, while all three smaller steps select three at $-0.6,0.3,0.7$ and agree within $4.5\times10^{-12}$ in $M_u$ norm.

\FloatBarrier

Nevertheless, the coarse endpoint has lower KWC energy ($3.357468296$ versus $3.639037573$) and smaller Potts distance ($0.006833$ versus $0.361967$). The refined candidate is nonglobal: the same-energy competitor $\overline E_h(u_P)=3.357696775$ gives gap $0.281340799$. Thus lower endpoint energy and agreement under time refinement answer different questions. These finite steps do not prove a $\Delta t\to0$ limit; the deterioration from $s=10$ to $40$ is an example of selection, not an assertion about every path as $s\to\infty$.
\FloatBarrier

\subsection{Partition, contrast and the static comparison}\label{sec:static}
To separate partition error from level bias, denote a raw endpoint by $u_{\rm raw}$. Detect blocks $I_j$ at $|Du_{\rm raw}|>10^{-3}$, let $c_j$ be its mean on each block, and define
\[
 u_{\rm blk}=\sum_jc_j\mathbf1_{I_j},\qquad
 u_{\rm refit}=\sum_j\bar g_j\mathbf1_{I_j},\qquad \bar g_j=|I_j|^{-1}\int_{I_j}g_h.
\]
The zero mean of $g_h-\bar g_j$ on each block gives
\begin{equation}\label{eq:refit}
\begin{split}
 E_{P,h}(u_{\rm blk})-E_{P,h}(u_{\rm refit})
 ={}&\frac\lambda2\sum_j|I_j|(c_j-\bar g_j)^2\\
 &+a\{\#J_h^{\rm exact}(u_{\rm blk})-\#J_h^{\rm exact}(u_{\rm refit})\}.
\end{split}
\end{equation}
The last term permits merged refitted levels. The exact Potts energy is evaluated on $u_{\rm blk}$: raw floating-point plateaux can have many tiny nonzero differences even when $\|u_{\rm raw}-u_{\rm blk}\|_\infty<4.5\times10^{-16}$. Table~\ref{tab:refit} shows that refitting the correct partition recovers $u_P$. For a wrong partition, lowering the Potts objective can instead increase distance to $u_P$: changing levels cannot repair interfaces.

For seven saved endpoints, the detected partitions agree at all six thresholds $10^{-4},10^{-3},10^{-2},0.05,0.1,0.2$. This finite check does not assert threshold independence for other states; Appendix~\ref{app:verification} reports the refit identity check.

\begin{table}[!htbp]
\centering\small
\caption{Fixed-partition diagnostic, $u_{\rm blk}\to u_{\rm refit}$. Exact counts are unchanged by refitting. All rows use multijump A, $\varepsilon=0.04$, $N=400$. At $s=40$, $k$ denotes $\Delta t=0.000625/k$.}\label{tab:refit}
\begin{tabular}{lrrr}\toprule
Source & Jumps & Distance to $u_P$ & $E_{P,h}$\\\midrule
$s=10$, fast&4&$0.484530\to0.529223$&$4.013659\to4.000000$\\
$s=10$, slow&2&$0.025064\to0$&$3.403526\to3.400385$\\
$s=40$, slow, $k=1$&2&$0.006833\to0$&$3.400618\to3.400385$\\
$s=40$, slow, $k=2$&3&$0.361967\to0.371288$&$3.711722\to3.711111$\\\bottomrule
\end{tabular}
\end{table}
\FloatBarrier

A different, static comparison holds $u_P$ fixed. Define $\Phi_s(r)=asr/(a+sr)$ and let $\mathcal J_s$ denote sharp finite-$s$ regularization plus fidelity (specified on $BV$ below). With jump sizes $r_1=151/130$, $r_2=25/26$ and fidelity $\mathcal F(u_P)=1.400384615$,
\begin{equation}\label{eq:fixed-candidate}
\begin{gathered}
 \mathcal J_s(u_P)=\mathcal F(u_P)+\Phi_s(r_1)+\Phi_s(r_2),\qquad
 \Delta_s:=E_{P,h}(u_P)-\mathcal J_s(u_P)=\sum_{j=1}^2\frac{a^2}{a+sr_j},\\
 R_{\varepsilon,s,h}:=\overline E_h^{\varepsilon,s}(u_P)-\mathcal J_s(u_P).
\end{gathered}
\end{equation}
For $(\varepsilon,s,N)=(0.08,10,200),(0.04,20,600),(0.02,40,1600)$, $\Delta_s$ decreases from $0.173471$ to $0.046411$, and $R_{\varepsilon,s,h}$ from $0.002759$ to $0.000932$, always at this same $u_P$. The latter mixes thickness and mesh effects and is not a pure $\varepsilon$ error. Separate dynamic runs at the middle triple select two, two and three interfaces under time refinement; that unresolved selection supplies no dynamic joint-limit conclusion.
\FloatBarrier

\section{Contrast-dependent segmentation and comparison with other models}\label{SCO}

\leavevmode\KWCRev{Sections~\ref{sec:scalar}--\ref{sec:calibration} analyze global minimizers of one-dimensional sharp-interface variational problems for two-step data: finite-$s$ KWC, ROF and Potts. These analytic reductions and thresholds concern minimizers, not coupled-flow endpoints. For the input with slopes and a jump in Section~\ref{sec:mixed}, we compute finite-$\varepsilon$ KWC stationary candidates by the block-proximal time evolution of Section~\ref{SR}, and compare their shapes with discrete-global Potts and Mumford--Shah solutions obtained by dynamic programming and the convex ROF minimizer, at fixed calibration. This comparison neither certifies KWC global optimality nor ranks models by raw values of their different energies.}

\subsection{Exact global response for two-step data}\label{sec:scalar}
Let $a,s,\lambda,\ell,\rho>0$. For the input \eqref{eq:two-step-data}, with no prescribed boundary values, consider the functional on all of $BV(I)$
\begin{equation}\label{eq:sharp-bv}
\begin{split}
 \mathcal J_s(u)&=\frac\lambda2\int_I|u-g|^2+sTV_{K_s}(u),\qquad K_s(r)=\frac{ar}{a+sr},\\
 TV_{K_s}(u)&=|D^au|(I)+|D^cu|(I)+\sum_{x\in J_u}K_s(|[u](x)|).
\end{split}
\end{equation}
Both absolutely continuous and Cantor variation are retained. Its jump cost is $\Phi_s=sK_s$ and its diffuse coefficient is $s$. \KWCRev{Division by $s>0$ puts \eqref{eq:sharp-bv} in the cited normalization with fidelity parameter $\lambda/s$; $K_s$ satisfies (K1)--(K3). The direct two-step argument below further characterizes every minimizer as constant on each half-interval.} Define the global contrast set
\begin{equation}\label{eq:contrast-set}
 \mathcal D_s(\lambda,\rho)=\mathop{\rm argmin}_{0\le d\le\rho}J_s(d),\qquad
 J_s(d)=\frac{\lambda\ell}{4}(\rho-d)^2+\frac{asd}{a+sd}.
\end{equation}

\begin{prop}[Two-step global response]\label{prop:two-step}
Every global minimizer of \eqref{eq:sharp-bv} is $u_d$ in \eqref{eq:two-step-data} for $d\in\mathcal D_s(\lambda,\rho)$, and $\mathcal J_s(u_d)=J_s(d)$. The detection threshold is
\begin{equation}\label{eq:scalar-threshold}
 \lambda_{\rm crit}=\begin{cases}
 2s/(\ell\rho),&s\rho\le a/2,\\
 4a/\{\ell(\rho+a/(2s))^2\},&s\rho>a/2.
 \end{cases}
\end{equation}
\KWCRev{The minimizing contrast set is}
\[
\KWCRev{\mathcal D_s(\lambda,\rho)=
\begin{cases}
 \{0\},&\lambda<\lambda_{\rm crit},\\
 \{0\},&\lambda=\lambda_{\rm crit},\ s\rho\le a/2,\\
 \{0,\rho-a/(2s)\},&\lambda=\lambda_{\rm crit},\ s\rho>a/2,\\
 \{d_s^{\rm glob}(\lambda,\rho)\},&\lambda>\lambda_{\rm crit}.
\end{cases}}
\]
\KWCRev{Here $d_s^{\rm glob}(\lambda,\rho)\in(0,\rho)$ is the unique positive global minimizing contrast above threshold. It satisfies the stationary equation below, which may have more than one positive root:}
\begin{equation}\label{eq:scalar-shrink}
 \rho-d=\frac{2a^2s}{\lambda\ell(a+sd)^2}>0.
\end{equation}
For $s\rho\le a/2$ this contrast tends continuously to zero at the threshold.
\end{prop}
\begin{proof}
\emph{1. Averaging.} The increasing, concave function $K_s$ is subadditive, $K_s(0)=0$ and $K_s(r)\le r$. With $D=|D^au|(I)+|D^cu|(I)$ and jump magnitudes $r_j$, subadditivity and continuity for a countable sum imply
\[
 TV_{K_s}(u)=D+\sum_jK_s(r_j)\ge K_s(D+\sum_jr_j)=K_s(TV(u)).
\]
\KWCRev{Define the half-interval averages and their two-constant reconstruction by}
\[
\KWCRev{\begin{gathered}
 c_L=\frac1\ell\int_{-\ell}^0u(x)\,dx,\qquad
 c_R=\frac1\ell\int_0^\ell u(x)\,dx,\\
 \widetilde u(x)=\begin{cases}c_L,&-\ell<x<0,\\c_R,&0<x<\ell.\end{cases}
\end{gathered}}
\]
\KWCRev{Since $|c_R-c_L|\le TV(u)$,}
\[
 TV_{K_s}(\widetilde u)=K_s(|c_R-c_L|)\le K_s(TV(u))\le TV_{K_s}(u).
\]
Strict Jensen inequality decreases fidelity unless $u$ was already constant on each half. Every minimizer has this form. Writing $m=(c_L+c_R)/2$, $d=c_R-c_L$, fidelity is
$\lambda\ell(m-\rho/2)^2+\lambda\ell(\rho-d)^2/4$.
Minimizing in $m$ gives $m=\rho/2$; replacing negative $d$ by $|d|$ and truncating $d>\rho$ to $\rho$ decrease the objective. \KWCRev{This yields \eqref{eq:contrast-set}. Since $J_s$ is continuous on the compact interval $[0,\rho]$, it attains a global minimum at some $d\in[0,\rho]$; the reduction then gives a global minimizer $u_d$ of $\mathcal J_s$ on $BV(I)$.}

\emph{2. Threshold and equality.} For $d>0$,
\[
 J_s(d)-J_s(0)=d\left\{-\frac{\lambda\ell(2\rho-d)}4+\frac{as}{a+sd}\right\}.
\]
Thus $\lambda_{\rm crit}=\inf_{0<d\le\rho}4as/[\ell(2\rho-d)(a+sd)]$. \KWCRev{Its $d$-dependent factor $(2\rho-d)(a+sd)=2a\rho+(2s\rho-a)d-sd^2$ is strictly concave in $d$ since its second derivative is $-2s<0$. It is maximized on $[0,\rho]$ at $d_* =\rho-a/(2s)$ when positive, and otherwise at zero.} This proves \eqref{eq:scalar-threshold}. If $d_*\le0$, every $d>0$ has strictly smaller denominator, also at $s\rho=a/2$; equality leaves only zero. If $d_*>0$, the equality set is exactly $\{0,d_*\}$. Below threshold every positive contrast costs more; above it some positive contrast costs less. Compactness and uniqueness at the continuous threshold imply convergence of minimizers to zero there.

\emph{3. Positive uniqueness.} Since $J_s'(\rho)>0$, a positive minimizer is interior. Put
\[
 \Psi_s(d)=\frac{\lambda\ell}{2}(\rho-d)(a+sd)^2-a^2s,\qquad
 J_s'(d)=-\Psi_s(d)/(a+sd)^2.
\]
Its derivative $\Psi_s'(d)=\lambda\ell(a+sd)(2s\rho-a-3sd)/2$ has at most one interior zero, a maximum, and $\Psi_s(\rho)<0$. Hence $J_s$ has at most one interior local minimum (the larger root when there are two). Step 2 selects it uniquely above threshold. Its stationary equation gives \eqref{eq:scalar-shrink}.
\end{proof}
\KWCRev{The reduction concerns the sharp-interface functional $\mathcal J_s$ defined on $BV(I)$ in \eqref{eq:sharp-bv}, after $\varepsilon\downarrow0$ at fixed finite $s$, for data constant on each half-interval. It does not apply to the unrestricted coupled finite-$\varepsilon$ KWC energy or to the input with slopes in Section~\ref{sec:mixed}.}

For comparison, the scalar ROF and Potts objectives are
\[
 J_{\rm ROF}(d)=\frac{\lambda\ell}{4}(\rho-d)^2+\beta d,\qquad
 J_P(d)=\frac{\lambda\ell}{4}(\rho-d)^2+a_P\mathbf1_{\{d>0\}}.
\]
Their full minimizing contrast sets are
\begin{equation}\label{eq:rof-potts-response}
\begin{split}
 \mathcal D_{\rm ROF}&=\{\max(\rho-2\beta/(\lambda\ell),0)\},\\
 \mathcal D_P&=\begin{cases}\{0\},&\lambda\ell\rho^2<4a_P,\\
 \{0,\rho\},&\lambda\ell\rho^2=4a_P,\\
 \{\rho\},&\lambda\ell\rho^2>4a_P.
 \end{cases}
\end{split}
\end{equation}
Averaging proves the ROF reduction. For Potts, the best constant costs $\lambda\ell\rho^2/4$, every nonconstant finite-energy function costs at least $a_P$, and only the input attains that cost with zero fidelity. This also proves the equality set for minimizing functions $u_d$.

Figure~\ref{fig:lambda-response} fixes $a=\ell=\rho=1$, $\beta=5/6=\Phi_5(1)$ and main Potts $a_P=1$. It shows continuous detection, its boundary $s\rho=a/2$, and discontinuous coexistence. Each numerical response compares every stationary root with both endpoints by energy, retaining ties; a positive root alone is not the global response. Roots are bracketed on monotone intervals of $\Psi_s$ separated by $(2s\rho-a)/(3s)$ when interior; interval endpoints are tested for double roots. Energies within $2\times10^{-11}\max(1,|J_{\min}|)$ are retained. The exact equality sets are those of Proposition~\ref{prop:two-step}, not definitions by tolerance. Appendix~\ref{app:verification} summarizes independent numerical checks.

\subsection{Calibration and contrast response}\label{sec:calibration}
Keep $a=\ell=1$ and $\beta=5/6$ fixed as $s$ and input height vary. Main Potts uses $a_P=1$, the limiting KWC jump cost; a separate equal-cost control uses $a_P=5/6$, matching $\Phi_5(1)$. Table~\ref{tab:responses} shows that this choice affects detection. The control retains contrast one at $(\lambda,\rho)=(3.5,1)$, whereas main Potts selects zero.

\KWCRev{At fixed $\lambda=3.5$, define the threshold for detection of a positive global contrast by}
\[
\KWCRev{\rho_{\rm crit}:=\inf\{\rho>0:\ \mathcal D_{\rm model}(3.5,\rho)\cap(0,\rho]\ne\emptyset\}.}
\]
\KWCRev{Here $\mathcal D_{\rm model}$ denotes $\mathcal D_s$ for KWC and the corresponding minimizing set in \eqref{eq:rof-potts-response} for ROF or Potts. The infimum allows both coexistence with a positive state at the threshold and continuous detection with zero contrast at the threshold.}

\begin{table}[!htbp]
\centering\small
\caption{Fixed calibration and global two-step responses. $\lambda_{\rm crit}$ is at $\rho=1$; $\rho_{\rm crit}$ is at $\lambda=3.5$; $d$ is at $(3.5,1)$. Equality sets are given by Proposition~\ref{prop:two-step} and \eqref{eq:rof-potts-response}.}\label{tab:responses}
\begin{tabular}{lrrrr}\toprule
Model & Height-one cost & $\lambda_{\rm crit}$ & $\rho_{\rm crit}$ & $d$\\\midrule
KWC, $s=5$&$5/6$&3.305785&0.969045&0.906687\\
KWC, $s=20$&$20/21$&3.807258&1.044045&0\\
ROF, $\beta=5/6$&$5/6$&1.666667&0.476190&0.523810\\
Potts, $a_P=1$&1&4.000000&1.069045&0\\
Potts control, $a_P=5/6$&$5/6$&3.333333&0.975900&1\\\bottomrule
\end{tabular}
\end{table}

\begin{figure}[!htbp]
\centering\includegraphics[width=\textwidth]{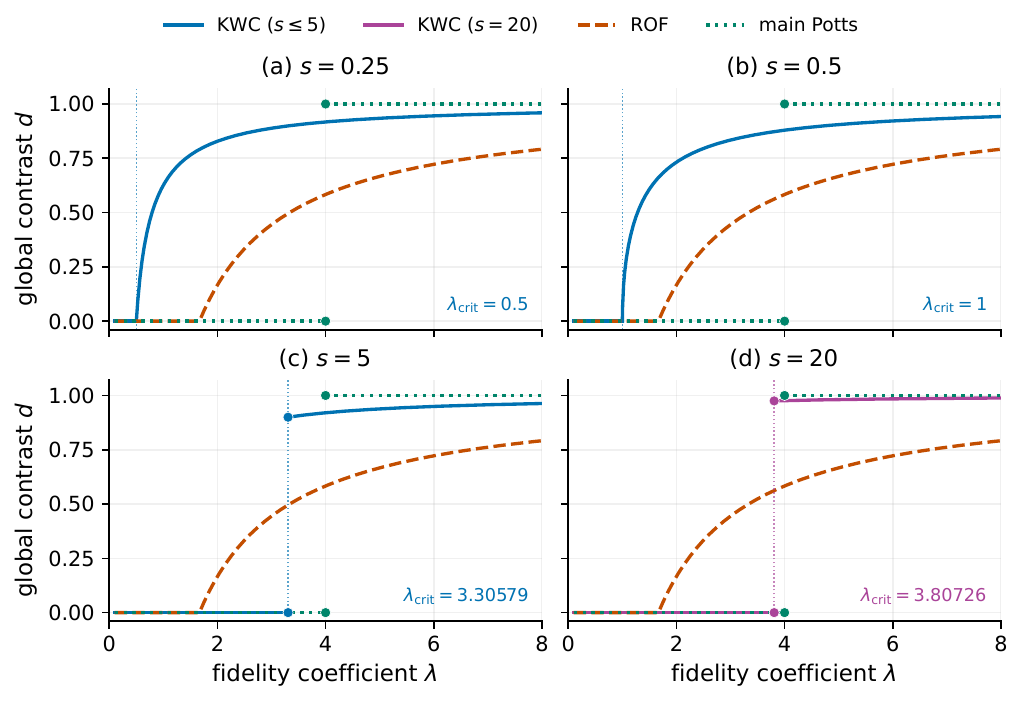}
\caption{Global sharp two-step contrast sets versus $\lambda$ at $a=\ell=\rho=1$, fixed $\beta=5/6$, $a_P=1$. Panels vary $s$. Filled dots include both minimizing contrasts at coexistence; the vertical interval between them is not included. Thresholds follow Proposition~\ref{prop:two-step}. \protect\KWCRev{Only global minimizing contrasts are shown; nonglobal stationary states and flow selections are not plotted.}}\label{fig:lambda-response}
\end{figure}
\FloatBarrier

At this same parameter point KWC with $s=20$ has a positive local minimum at $d=0.972681878$, but $J_{20}=0.951761936$ exceeds $J_{20}(0)=0.875$. \KWCRev{Thus the global response is $d=0$, and the positive local minimum is omitted from Figure~\ref{fig:lambda-response}. Equation~\eqref{eq:scalar-shrink} is a necessary stationarity condition for a positive global minimizer; two positive roots can represent a local maximum and a local minimum, so energy comparison with the endpoints is required. The ROF/Potts comparison concerns global contrast sets, detection thresholds and shrinkage, rather than local solutions or gradient-flow endpoints.} After detection, ROF subtracts $2\beta/(\lambda\ell)$, KWC has the positive contrast-dependent shrinkage \eqref{eq:scalar-shrink}, and Potts keeps the full input contrast. A lower detection threshold alone does not imply better reconstruction.

\subsection{A signal with slopes and a jump}\label{sec:mixed}
Consider the noiseless input
\begin{equation}\label{eq:mixed-data}
 g(x)=\begin{cases}0.4(x+1),&-1<x<0,\\0.4(x+1)+1,&0<x<1.\end{cases}
\end{equation}
Its true central jump is $1$, whereas its half-interval means are $0.2,1.6$, with difference $1.4$. All models use $N=400$, $h=0.005$ and fidelity $\lambda\|u-g_h\|_{M_u}^2/2$ with $\lambda=10$. Continuum fidelity exceeds it by the constant $\lambda(0.4)^2h^2/12=3.333333\times10^{-6}$.

KWC uses $a=1$, $\varepsilon=0.04$, $s=5,20$; Potts uses $a_P=1$; ROF uses $\beta=5/6$. For MS set $\alpha=1$, $\mu_{\rm MS}=0.02,0.1,0.5$ and solve
\begin{equation}\label{eq:ms-discrete}
 \min_{u\in\mathbb R^N,\,\mathcal C\subset\{1,\ldots,N-1\}}
 \left\{\frac\lambda2\|u-g_h\|_{M_u}^2+\frac{\mu_{\rm MS}}{2h}\sum_{i\notin\mathcal C}(u_{i+1}-u_i)^2+\alpha\#\mathcal C\right\}.
\end{equation}
Here $\mu_{\rm MS}$ is the gradient coefficient called $s$ in \eqref{EIMS}. The native cut set $\mathcal C$ removes difference penalties; cell values within each segment are free, not constrained to affine functions. Segment quadratic solves and dynamic programming give a discrete-global MS solution; Potts is likewise discrete-global, ROF convex, and KWC a finite-width stationary candidate. For MS, \eqref{eq:bellman} uses $\gamma=\alpha$ and $C(k,j)$ equal to the minimum of fidelity plus the gradient term over the free cell values in that interval, with no penalty across its ends. Appendix~\ref{app:references} gives the Schur recursion and reconstruction.

For each $s$, KWC starts at $u^0=g$ with A/B phase preparation and $\tau_v=1,25$, giving eight base runs at $\Delta t_0=0.0003125$, $\tau_u=1$, \KWCRev{$T_{\rm cap}=20$ for each run.} At each $s$, their largest pairwise distance is below $2.2\times10^{-9}$ and energy spread below $8\times10^{-14}$. A/unit at $s=5$ and B/unit at $s=20$ have two time halvings and a matched-step $N=800$ check, six further runs. Adjacent time-refined endpoints differ by less than $1.1\times10^{-12}$; coarse-to-fine grid distances are $2.94\times10^{-5}$ and $9.64\times10^{-6}$. These comparisons support the shapes, not a convergence order or an advantage of one start.

\begin{figure}[!htbp]
\centering\includegraphics[width=\textwidth]{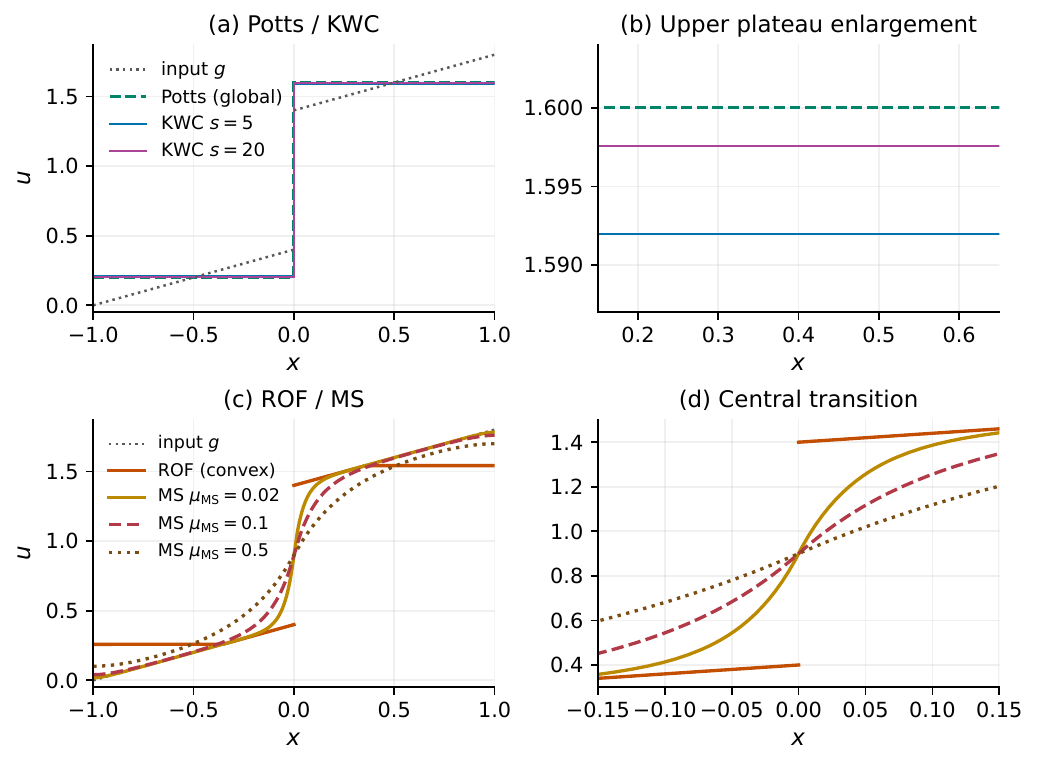}
\caption{Mixed input with slope $0.4$ and true jump $1$. (a,b) Cellwise Potts/KWC profiles and upper-plateau zoom; KWC uses $s=5$ A/unit at $\Delta t_0/4$ and $s=20$ B/unit at $\Delta t_0$. (c,d) ROF/MS and central zoom. ROF is joined between centres separately on each half; MS within native segments. Outermost values are extended constantly. These display interpolants do not change discrete energies.}\label{fig:mixed}
\end{figure}

Figure~\ref{fig:mixed} separates model groups and preserves the central discontinuities. Potts levels equal the half means; KWC loses the slopes with levels approximately $0.207998,1.592002$ at $s=5$ and $0.202403,1.597597$ at $s=20$. Their contrasts exceed the true jump $1$ while falling below $1.4$; the two-step proposition cannot be applied to that jump in this mixed input.

\begin{samepage}
All three MS solutions have no cuts: their optimized no-cut energies are $0.122686,0.304318,0.816382$, below $\alpha=1$, while any cut partition costs at least $1$. Their displayed interpolants are therefore continuous transitions. Table~\ref{tab:mixed-metrics} reports primary shape measurements. The trace estimate, for $k=N/2$, is
\begin{equation}\label{eq:traces}
 \widehat d=(\frac32u_{k+1}-\frac12u_{k+2})-(\frac32u_k-\frac12u_{k-1}).
\end{equation}
For no-cut MS it extrapolates two local lines and is not the jump of its continuous interpolant, which is zero.
\end{samepage}

\begin{table}[!htbp]
\centering\small
\caption{Mixed-input shape measurements at $N=400$. Native cuts refer only to partition models; $\widehat d$ is \eqref{eq:traces}. Distance to noiseless data measures deformation, not denoising accuracy.}\label{tab:mixed-metrics}
\begin{tabular}{lrrr}\toprule
Model & Native cuts & $\widehat d$ & $\|u-g_h\|_{M_u}$\\\midrule
Potts&1&1.400000&0.163297\\
KWC, $s=5$&---&1.384003&0.163689\\
KWC, $s=20$&---&1.395194&0.163333\\
ROF&---&1.000000&0.169376\\
MS, $\mu_{\rm MS}=0.02$&0&0.005901&0.105558\\
MS, $\mu_{\rm MS}=0.10$&0&0.001219&0.158557\\
MS, $\mu_{\rm MS}=0.50$&0&0.000247&0.244610\\\bottomrule
\end{tabular}
\end{table}
\FloatBarrier

The stopping tests and finite refinements leave KWC as a numerical stationary candidate, without a global certificate. Appendix~\ref{app:verification} summarizes the numerical checks and their distinct scopes.

\FloatBarrier

\KWCRev{
\section{Conclusions from the numerical experiments}\label{sec:numerical-conclusions}
The examples in Sections~\ref{SR} and \ref{SCO} support three conclusions with distinct scopes.}
\begin{enumerate}
\renewcommand{\labelenumi}{\KWCRev{\theenumi.}}
\item \KWCRev{\textbf{Energy convergence does not certify minimization by flow.}
Section~\ref{SCE} concerns static $\Gamma$-convergence to Potts. At finite parameters, explicit competitors for the same KWC energy show that some computed stationary candidates are not global minimizers.}
\item \KWCRev{\textbf{State selection depends on dynamics and resolution.}
Phase preparation, relative relaxation, continuation and time step can affect the selected states in the reported examples. Dissipation and small residuals give no global certificate; finite refinements and symmetric semidiscrete BDF checks establish neither a general continuous-time selection law nor one for asymmetric problems.}
\item \KWCRev{\textbf{Detection, shrinkage and model comparison answer different questions.}
Proposition~\ref{prop:two-step} gives the exact global two-step response over all of $BV(I)$ for the sharp finite-$s$ model, including thresholds, coexistence and shrinkage; it is not a global result for finite-$\varepsilon$ flow. Mixed-signal and fixed-calibration comparisons depend on input structure and penalty choices, and establish no universal ordering of KWC, Potts, ROF and MS.}
\end{enumerate}

\begin{appendices}
\section{Numerical details and verification}\label{app:numerics}

\subsection{Weighted-TV gap and solution accuracy}\label{app:gap}
For the coefficients $f,q,w$ of Section~\ref{sec:discrete}, the primal objective $P$ and unscaled dual objective $Q$ are
\[
 P(u)=\frac q2\|u-f\|_2^2+\sum_iw_i|(Du)_i|,\qquad
 Q(p)=p^TDf-\frac1{2q}\|D^Tp\|_2^2,\quad |p_i|\le w_i.
\]
Expansion gives, for feasible $p$,
\begin{equation}\label{eq:tv-gap}
 P(u)-Q(p)=\frac1{2q}\|q(u-f)+D^Tp\|_2^2
 +\sum_i\{w_i|(Du)_i|-p_i(Du)_i\}\ge0.
\end{equation}
Reconstruction $u=f-D^Tp/q$ cancels the square. Equation~\eqref{eq:u-dual} minimizes $-qQ$; the recorded gap is the remaining sum in $P-Q$, clipped below at zero for roundoff. The exact feasible gap bounds primal suboptimality, but its floating-point clipped value is not a certified upper bound and is not an additional stopping test.

The active-set solver starts with zero or a prior flux clipped to the box. It fixes active values at $\pm w_i$ and solves tridiagonal free-variable systems. Bound violations trigger a feasible line search to the first bound; otherwise the worst wrong-sign multiplier is released. Writing $T=DD^T$, $b=qDf$, the active-bound sign test is
\[
 \max_{\text{active }i:\,w_i>2\times10^{-12}}\sigma_i(Tp-b)_i
 \le2\times10^{-12}\max(1,\|b\|_\infty),\qquad \sigma_i=\pm1.
\]
Weights at or below $2\times10^{-12}$ are treated as zero-width in this sign test, and the final flux is clipped to the actual box. Failure after 20000 iterations raises an error. Phase and free-variable systems use direct banded solves without an iterative tolerance; no clipping of $v$ is applied. The coupled stopping rule remains Table~\ref{tab:stopping}.

\subsection{Interval and symmetric reference calculations}\label{app:references}
For the MS interval cost in \eqref{eq:bellman}, put $t=\lambda h$, $k=\mu_{\rm MS}/h$. Eliminating all but the last value $z$ writes a prefix cost as $Q+A_0(z-m)^2/2$. Initially $Q=0$, $A_0=t$, $m=g_l$; appending $g_r$ gives
\[
 c=\frac{kA_0}{k+A_0},\quad A_0^{\rm new}=t+c,\quad
 m^{\rm new}=\frac{tg_r+cm}{t+c},\quad
 Q^{\rm new}=Q+\frac{tc}{2(t+c)}(g_r-m)^2.
\]
The interval minimum is $Q$. All costs take $O(N^2)$ time and storage. The same predecessor tie rule as for Potts is used. Tridiagonal solves reconstruct the selected intervals in $O(N)$ time, with free endpoint values and no cross-cut difference penalty.

For the independent two-step BDF reference, assume $d>0$, symmetric $v$, and a nonnegative central minimum $v_*=e_*^Tv$. The semidiscrete system \eqref{eq:semidiscrete} reduces to
\begin{equation}\label{eq:bdf-reference}
 \tau_u\dot d=\lambda(\rho-d)-\frac{2s}{\ell}v_*^2,\qquad
 \tau_vM_v\dot v=-A(v-\mathbf1)-2sd\,e_*e_*^Tv.
\end{equation}
Indeed, for $k=N/2$ the flux $p_j=sv_*^2\min\{j/k,(N-j)/k\}$ has constant slope on each half, saturates the central bound and satisfies $|p_j|\le sv_j^2$. At downward extinction $d=0$, the constant state requires central flux $\lambda\ell\rho/2$ and is admissible when $2sv_*^2\ge\lambda\ell\rho$. The code tests this condition with absolute tolerance $10^{-7}$ and then evolves the fixed-$u$ linear phase equation spectrally. Symmetry and central minimality were checked at sampled times, not proved invariant for all times.

BDF uses an analytic Jacobian and relative/absolute tolerances $10^{-9}/10^{-11}$. Tightening these to $2\times10^{-11}/2\times10^{-13}$ changes $d,v$ by less than $3.3\times10^{-8},4.0\times10^{-8}$ on $0\le t\le2$. This is a symmetric semidiscrete check, not a test of asymmetric flow or the continuum PDE.

\subsection{Scope of numerical verification}\label{app:verification}
Recorded histories comprise 122 two-step, 42 multijump and 14 mixed runs. Their largest positive signed defects in \eqref{eq:discrete-dissipation} are below $1.2\times10^{-13}$, $4.9\times10^{-13}$ and $2.3\times10^{-13}$, respectively. Separate static evaluations of 64 saved endpoints give energy differences below $1.8\times10^{-15}$ and square-completion residuals of order $10^{-15}$; seven block-refit identities have residuals below $5.4\times10^{-16}$. Diagnostic-flux box excess is zero, while stationary-flux box excess and mean defect are below $1.43\times10^{-8}$ and $4.39\times10^{-13}$. These are observed floating-point checks, not energy-error bounds for nonconvex KWC candidates.

Nine lightweight tests cover independent KWC energy and a coupled step, exhaustive Potts/MS partitions for $N\le8$, dense MS interval solves, an independent ROF dual check, scalar comparisons, double roots and ties, subadditivity, and exclusion of slopes from threshold jump counts. Separately, 48 recorded scalar comparisons with minimization on 128 subintervals give energy differences below $2.3\times10^{-16}$; the recorded parameter sweep has scaled stationary-root residuals below $3.6\times10^{-15}$. These test populations are distinct from the recorded full histories and the 64 endpoint evaluations.
\end{appendices}


\section*{Author contribution statement}

Y. Giga organized this project and wrote most of the introduction and Section 2. J. Okamoto contributed to giving  proofs of several results in Section 2 and H. Kuroda confirmed.
K. Sakakibara did all numerical results and wrote Sections 3, 4 and 5. All authors reviewed the manuscript. 
GPT-6 Astra was used to assist with English language editing and verification of the mathematical arguments in this manuscript. All authors have carefully reviewed the entire manuscript and independently verified the correctness of its contents.

\section*{Declaration of competing interest}
The authors declare that they have no known competing financial interests or personal relationships that could have appeared to influence the work reported in  this paper.

\section*{Data availability statement}
No datesets were generated or analyzed during the current study.

\section*{Acknowledgements}

The work of the first author was partly supported by JSPS KAKENHI Grant Numbers JP24K00531, JP24H00183, and by Daikin Industries, Ltd.
 The work of the third author was partly supported by JSPS KAKENHI Grant Number JP26K22268.
 The work of the fourth author was partly supported by JSPS KAKENHI Grant Numbers JP22K03425, JP22K18677, JP23H00086, JP25K00918, 26H02185, JP26K22268.
%

\end{document}